\documentclass[11pt]{article}

\usepackage[a4paper,margin=1in]{geometry}
\usepackage{amsmath}
\usepackage{amssymb}
\usepackage{amsthm}
\usepackage{empheq}
\usepackage{stmaryrd}
\usepackage{bm}
\usepackage{booktabs}
\usepackage{multirow}
\usepackage{tikz}
\usepackage{graphicx}
\usepackage{subcaption}
\usepackage[hidelinks]{hyperref}
\usepackage[capitalize,nameinlink]{cleveref}

\numberwithin{equation}{section}
\numberwithin{figure}{section}
\numberwithin{table}{section}

\theoremstyle{plain}
\newtheorem{theorem}{Theorem}[section]
\newtheorem{lemma}[theorem]{Lemma}
\newtheorem{proposition}[theorem]{Proposition}
\theoremstyle{definition}
\newtheorem{definition}[theorem]{Definition}
\newtheorem{assumption}[theorem]{Assumption}
\newtheorem{remark}[theorem]{Remark}

\crefname{section}{section}{sections}
\crefname{subsection}{subsection}{subsections}
\crefname{figure}{Figure}{Figures}
\crefname{table}{Table}{Tables}
\crefname{appendix}{Appendix}{Appendices}
\crefname{subappendix}{Appendix}{Appendices}
\crefname{assumption}{Assumption}{Assumptions}
\crefname{remark}{Remark}{Remarks}
\crefformat{equation}{\textup{#2(#1)#3}}
\crefrangeformat{equation}{\textup{#3(#1)#4--#5(#2)#6}}
\crefmultiformat{equation}{\textup{#2(#1)#3}}{ and \textup{#2(#1)#3}}{, \textup{#2(#1)#3}}{, and \textup{#2(#1)#3}}
\Crefformat{equation}{#2Equation~\textup{(#1)}#3}
\crefdefaultlabelformat{#2\textup{#1}#3}

\hypersetup{
  pdftitle={An Optimally Convergent and Locking-Free Multiplier Method for Signorini--Tresca Frictional Contact Based on Strongly Symmetric Staggered Discontinuous Galerkin},
  pdfauthor={Bohan Yang and Eric T. Chung}
}

\newcommand{\grad}{\nabla}
\DeclareMathOperator{\divg}{div}
\DeclareMathOperator{\curl}{curl}
\DeclareMathOperator{\tr}{tr}
\DeclareMathOperator{\dev}{dev}
\newcommand{\abs}[1]{\lvert #1 \rvert}
\newcommand{\norm}[1]{\lVert #1 \rVert}
\newcommand{\jump}[1]{\llbracket #1 \rrbracket}
\newcommand{\defeq}{\triangleq}
\newcommand{\trans}{\mathsf{T}}
\newcommand{\sysref}[2]{\hyperref[#1]{\textup{(#2)}}}
\newcommand{\vect}[1]{\bm{#1}}
\newcommand{\matr}[1]{\bm{#1}}
\newcommand{\lab}[1]{\mathrm{#1}}
\newcommand{\Tc}{\mathcal{T}}
\newcommand{\Fc}{\mathcal{F}}
\newcommand{\Kc}{\mathcal{K}}
\newcommand{\Mc}{\mathcal{M}}
\newcommand{\Rb}{\mathbb{R}}
\newcommand{\Vb}{\mathbb{V}}
\newcommand{\Mb}{\mathbb{M}}
\newcommand{\Sb}{\mathbb{S}}
\newcommand{\Xb}{\mathbb{X}}
\newcommand{\Ac}{\mathcal{A}}
\newcommand{\Cc}{\mathcal{C}}
\newcommand{\Pc}{\mathcal{P}}
\newcommand{\sfr}{\mathfrak{s}}
\newcommand{\Ffr}{\mathfrak{F}}
\newcommand{\gfr}{\mathfrak{g}}
\newcommand{\wfr}{\mathfrak{w}}
\newcommand{\cfr}{\boldsymbol{\mathfrak{c}}}
\newcommand{\dfr}{\boldsymbol{\mathfrak{d}}}

\title{An Optimally Convergent and Locking-Free Multiplier Method for Signorini--Tresca Frictional Contact Based on Strongly Symmetric Staggered Discontinuous Galerkin}

\author{Bohan Yang\thanks{Department of Mathematics, The Chinese University of Hong Kong, Hong Kong Special Administrative Region (\texttt{bhyang@math.cuhk.edu.hk}).}
\and Eric T. Chung\thanks{Department of Mathematics, The Chinese University of Hong Kong, Hong Kong Special Administrative Region (\texttt{tschung@math.cuhk.edu.hk}). Corresponding author.}}

\date{}

\begin{document}

\maketitle

\begin{abstract}
    Discretizations of frictional contact face several difficulties: preserving the contact-friction law exactly, attaining optimal convergence without discretization parameters, and remaining robust in the Lam\'e parameter $\lambda$. Building on a staggered discontinuous Galerkin (SDG) discretization, we propose a novel multiplier method for Signorini--Tresca frictional contact that addresses all of them. The stress and the displacement are discretized by SDG with strongly symmetric stress, and the contact traction is piecewise constant or discontinuous piecewise linear on the contact edges. Accordingly, the contact and friction conditions are imposed on the edge means or at the Gauss points, and the discrete contact-friction law holds exactly there. No penalty, Nitsche, or stabilization parameter is needed, the inf-sup condition between the traction and the displacement follows naturally from the staggered structure of SDG, and the scheme is stable uniformly in $\lambda$ and the friction bound. For the edge-mean treatment, we prove optimal-order error estimates, uniform in $\lambda$, for solutions in $H^{r}$ with $3/2 < r < 5/2$, the typical regularity of contact problems, with no assumption on the structure of the solution and no constancy requirement on the friction bound. The analysis rests on a new argument: the exact discrete contact-friction law reduces the consistency error to products of edge means of two functions whose product vanishes, which we bound at the optimal rate by developing two one-dimensional tools. Numerical experiments, including a singular Hertz-type problem, confirm the convergence rates and the robustness in $\lambda$.
\end{abstract}

\noindent\textbf{Keywords.} frictional contact, Signorini problem, Tresca friction, nearly incompressible elasticity, staggered discontinuous Galerkin method, multiplier method, strong symmetry, locking-free, optimal convergence

\noindent\textbf{MSC codes.} 65N30, 65N12, 74M15, 74S05

\section{Introduction} \label{sec:intro}

Robotic hands and grippers increasingly touch their environment through soft contact layers, such as silicone fingertips \cite{rus2015design, shintake2018soft} and the elastomer skins of vision-based tactile sensors \cite{sun2022soft}; these sensors estimate the contact traction and detect incipient slip from the deformation of the elastomer \cite{zhao2025embedding, lepora2026tactile}. Such elastomers are nearly incompressible, and the quantities of interest are the contact traction and the stick and slip states. A standard model is the Signorini problem with Tresca friction \cite{kikuchi1988contact, chouly2023finite} for a linearly elastic body with a large Lam\'e parameter $\lambda$. A discretization of this model should
\begin{itemize}
    \item[(a)] approximate the contact traction accurately;
    \item[(b)] preserve the contact-friction law exactly, so that the zones of stick, slip, and separation can be read off directly from the discrete solution;
    \item[(c)] admit optimal error estimates under the limited regularity of frictional contact problems;
    \item[(d)] be robust as $\lambda \to \infty$, i.e., free of locking.
\end{itemize}

Requirements (a) and (b) depend on how the contact and friction conditions are discretized. Multiplier methods take the contact traction as an unknown, impose its sign and friction-bound constraints strongly in the discrete multiplier space, and enforce the remaining conditions through a variational inequality \cite{haslinger1982approximation, wohlmuth2011variationally}. With a suitable combination of discrete spaces, the contact and friction conditions then hold exactly in a discrete sense, e.g., for weighted nodal gaps with dual multipliers \cite{hueber2008primaldual, wohlmuth2011variationally} or for the face means with facewise constant multipliers \cite{droniou2025analysis, droniou2026higher}, where it follows from the formulation but is not stated as such. The main difficulty of multiplier methods is the discrete inf-sup condition between the multiplier and the displacement traces; it is ensured, e.g., by a coarser multiplier mesh \cite{haslinger1982approximation} or by bubble functions \cite{droniou2025analysis}, or circumvented by a stabilization term \cite{banz2017stabilized, gustafsson2022stabilized}. Penalty and Nitsche methods need no multiplier and thus avoid this condition: penalty methods replace the constraints by a penalty term \cite{chouly2013penalty, dione2019optimal}, and Nitsche methods impose them weakly through consistent boundary terms \cite{chouly2014adaptation, chouly2018unbiased, chouly2020hybrid}. However, their discrete solutions satisfy the contact and friction conditions only approximately.

Requirement (c) is difficult for multiplier methods. The Tresca problem is a nonsmooth variational inequality of the second kind, and the consistency errors in the error analysis are hard to bound at the optimal rate without assumptions on the structure of the solution, such as on the transitions between contact and separation and between stick and slip \cite{wohlmuth2011variationally, chouly2014adaptation}. In addition, the regularity of the solution is in general limited to $H^{r}$ with $r < 5/2$, so low-order methods are of main interest \cite{moussaoui1992regularite, chouly2023finite}. The proven rates of multiplier methods do not exceed one \cite{haslinger1982approximation, haslinger2004mixed, baillet2006mixed, wohlmuth2011variationally, droniou2025analysis, droniou2026higher}, and their analyses require further restrictive assumptions, such as finitely many transitions \cite{haslinger1982approximation, baillet2006mixed} or estimates near the transitions \cite{wohlmuth2011variationally}, together with a constant or piecewise constant friction bound \cite{haslinger1982approximation, wohlmuth2011variationally, droniou2025analysis, droniou2026higher}. Stabilized multiplier methods give quasi-optimality without a rate \cite{gustafsson2022stabilized} or suboptimal rates \cite{banz2017stabilized}. In contrast, penalty and Nitsche methods attain the optimal rate without such assumptions \cite{chouly2014adaptation, chouly2018unbiased, dione2019optimal, chouly2020hybrid, chouly2023finite}, at the cost of penalty or Nitsche parameters that must be chosen with care. A recent augmented Lagrangian multiplier method attains rates above one \cite{droniou2026augmented}; however, it involves an augmentation parameter and a stabilization parameter, and its analysis requires a piecewise constant friction bound.

Requirement (d) is rarely addressed in the error analysis of frictional contact. Standard low-order conforming elements lock as $\lambda \to \infty$ \cite{boffi2013mixed}, and most error estimates for contact problems either do not track the dependence on $\lambda$ or assume a compressible material \cite{wohlmuth2011variationally}. For a hybrid high-order discretization with Nitsche's method, $\lambda$-robustness is observed numerically, but the proven error bound grows with $\lambda$ \cite{chouly2020hybrid}; for a polytopal multiplier method, $\lambda$-robustness is proved for the displacement but not for the contact traction \cite{droniou2026higher}. To our knowledge, no available method meets (a)--(d) together.

We propose a three-field multiplier method based on a strongly symmetric staggered discontinuous Galerkin (SDG) discretization \cite{chung2009optimal, kim2013staggered, lee2016analysis}, with the stress, the displacement, and the contact traction as unknowns. The SDG spaces are equal-order piecewise polynomial spaces on the Alfeld split of a triangulation, in which the displacement is continuous across the primal edges and the normal stress across the dual edges; they need no stabilization, and their inf-sup condition persists under strongly imposed symmetry \cite{chung2025stabilization, yang2026hybridized}. The contact traction is edgewise constant or linear on the contact edges. We define the contact nodes as the degrees of freedom of this space: (A) the edge means, or (G) the values at the two Gauss points of each edge. The contact and friction conditions are imposed node by node. Since the $L^{2}$ pairing of the traction with the displacement traces is computed exactly from the nodal values, the contact-friction law holds exactly at every contact node (\cref{prop:disc-law}). Owing to the staggered structure of SDG, the inf-sup condition between the traction and the displacement follows naturally from a local lifting (\cref{lem:inf-sup-cont}). The method has no penalty, Nitsche, or stabilization parameter, and it is stable uniformly in $\lambda$ and in the friction bound (\cref{thm:stab}).

We carry out the error analysis for treatment (A). If $\vect{u} \in H^{r}$, $3/2 < r < 5/2$, then
\begin{align*}
    \norm{\matr{\sigma} - \matr{\sigma}_{h}} + \norm{\vect{u} - \vect{u}_{h}} + \norm{\vect{\rho} - \vect{\rho}_{h}}_{H^{-1/2}, h} &\lesssim h^{r - 1}, \\
    \norm{\vect{u} - \vect{u}_{h}}_{H^{1}, h} &\lesssim h^{\min \{ r - 1, 1 \}},
\end{align*}
with constants independent of $h$ and $\lambda$ (\cref{thm:main-est}). No assumption is made on the structure of the solution, and the friction bound need not be constant; for $r > 2$, it is only required to have bounded growth near its zeros (\cref{asm:fric-bd}). These results rest on a new line of analysis: the exact discrete contact-friction law reduces the consistency error to products of edge means of complementary pairs, i.e., of two functions whose product vanishes, and we develop two tools that bound such products at the optimal rate (\cref{lem:prod-est,lem:trunc}). Compared with existing work:
\begin{itemize}
    \item to the best of our knowledge, this is the first error estimate of order higher than one for a parameter-free multiplier method for Tresca friction;
    \item at the same order as existing multiplier methods, i.e., for $3/2 < r < 2$, it requires neither assumptions on the structure of the solution nor a constant or piecewise constant friction bound;
    \item the estimates for all variables, including the contact traction, are uniform in $\lambda$.
\end{itemize}

The numerical experiments test treatments (A) and (G) on a smooth manufactured solution and on a Hertz-type problem with partial slip, whose solution is singular. For both treatments, they show the convergence rates, the robustness in $\lambda$, and the exact discrete contact-friction law. For smooth solutions, (G) converges at higher rates; for singular solutions, the two treatments give similar errors in the stress and the displacement. In both cases, (G), with twice as many contact nodes, gives a more accurate contact traction, whereas (A), with fewer constraints, needs fewer active-set iterations.

\Cref{sec:model} states the model problem, and \cref{sec:disc} introduces the scheme and the discrete contact-friction law. \Cref{sec:struct} proves well-posedness and stability, \cref{sec:err} carries out the error analysis, and \cref{sec:num} reports the numerical experiments. The appendices contain the proof of the symmetrization lemma (\cref{app:sym}), the proofs of two lemmas used in the error analysis (\cref{app:tech}), and the hybridization and the solver (\cref{app:hyb}).

\section{Model Problem} \label{sec:model}
\subsection{Incremental frictional contact} \label{sec:model-incr}

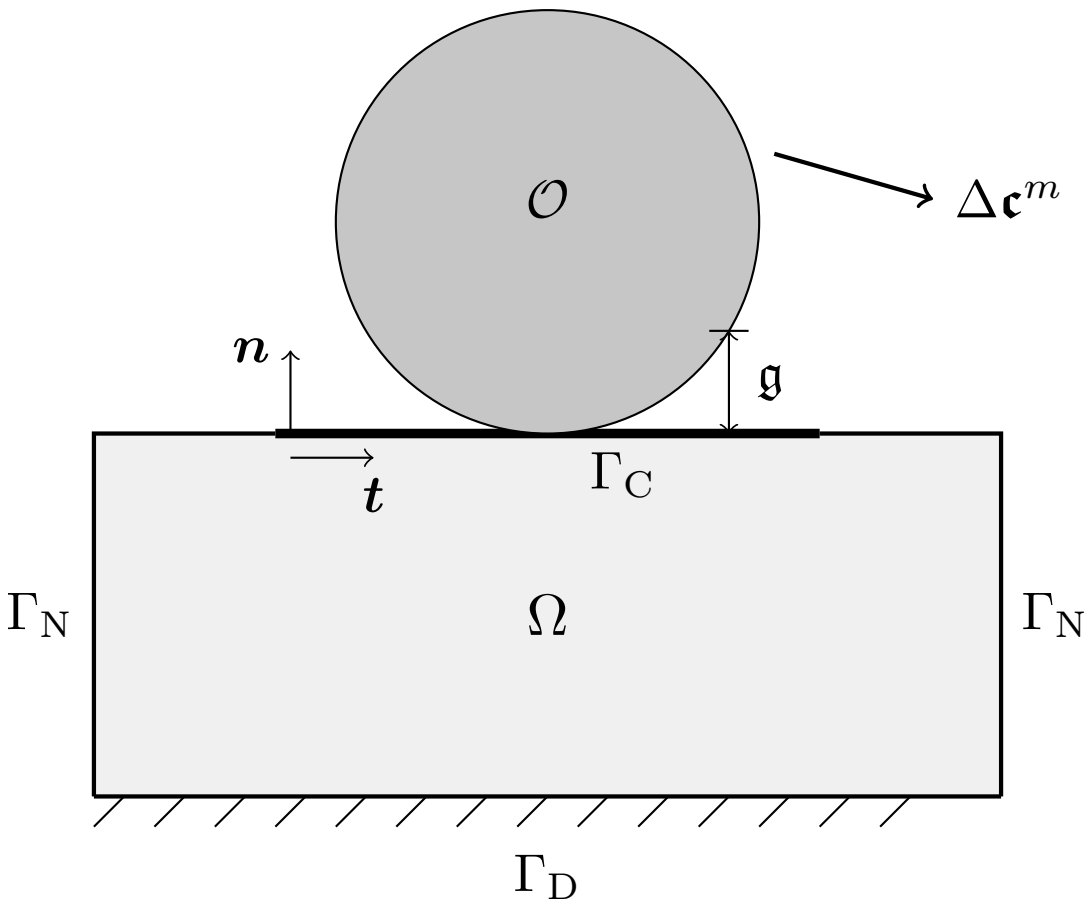
\begin{figure}[htbp]
    \centering
    \begin{tikzpicture}[scale=1.0]
        \fill[gray!12] (0,0) rectangle (6,2.4);
        \draw[thick] (0,0) -- (0,2.4) -- (1.2,2.4);
        \draw[thick] (6,0) -- (6,2.4) -- (4.8,2.4);
        \draw[thick] (0,0) -- (6,0);
        \foreach \x in {0.2,0.6,...,5.8} \draw (\x,0) -- (\x-0.2,-0.2);
        \draw[line width=1.8pt] (1.2,2.4) -- (4.8,2.4);
        \fill[gray!45] (3.0,3.8) circle (1.4);
        \draw (3.0,3.8) circle (1.4);
        \node at (3.0,3.95) {\small $\mathcal{O}$};
        \draw[->,thick] (4.5,4.25) -- (5.55,3.95) node[right] {\small $\Delta \cfr^{m}$};
        \draw[<->] (4.2,2.4) -- (4.2,3.079);
        \draw (4.07,2.4) -- (4.33,2.4);
        \draw (4.07,3.079) -- (4.33,3.079);
        \node[right] at (4.25,2.74) {\small $\gfr$};
        \draw[->] (1.3,2.4) -- (1.3,2.95) node[left] {\small $\vect{n}$};
        \draw[->] (1.3,2.24) -- (1.85,2.24) node[below] {\small $\vect{t}$};
        \node at (3.0,1.2) {$\Omega$};
        \node at (3.5,2.13) {\small $\Gamma_{\lab{C}}$};
        \node[left] at (0,1.2) {\small $\Gamma_{\lab{N}}$};
        \node[right] at (6,1.2) {\small $\Gamma_{\lab{N}}$};
        \node[below] at (3.0,-0.25) {\small $\Gamma_{\lab{D}}$};
    \end{tikzpicture}
    \caption{Model setting: the elastic body $\Omega$ is clamped on $\Gamma_{\lab{D}}$, loaded on $\Gamma_{\lab{N}}$, and may come into contact on $\Gamma_{\lab{C}}$; the rigid obstacle $\mathcal{O}$ is translated by $\Delta \cfr^{m}$ in step $m$, and $\gfr$ is the gap at a point of $\Gamma_{\lab{C}}$.}
    \label{fig:setting}
\end{figure}

A linearly elastic body is pressed and dragged by a rigid obstacle (\cref{fig:setting}). Its reference configuration $\Omega \subset \Rb^{2}$ is a bounded polygon with $\partial \Omega = \overline{\Gamma_{\lab{D}}} \cup \overline{\Gamma_{\lab{N}}} \cup \overline{\Gamma_{\lab{C}}}$, where $\Gamma_{\lab{D}}$, $\Gamma_{\lab{N}}$, and $\Gamma_{\lab{C}}$ are relatively open, pairwise disjoint, and of positive measure. The body is clamped on $\Gamma_{\lab{D}}$, loaded by a traction $\vect{g}_{\lab{N}}$ on $\Gamma_{\lab{N}}$, and may come into contact with the obstacle on $\Gamma_{\lab{C}}$. We assume that $\overline{\Gamma_{\lab{C}}} \cap \overline{\Gamma_{\lab{D}}} = \emptyset$ and that $\Gamma_{\lab{C}}$ is a straight segment, with constant outward unit normal $\vect{n}$ and unit tangent $\vect{t}$; on $\Gamma_{\lab{C}}$, a vector $\vect{v}$ is decomposed as $\vect{v} = v_{n} \vect{n} + v_{t} \vect{t}$, with $v_{n} \defeq \vect{v} \cdot \vect{n}$ and $v_{t} \defeq \vect{v} \cdot \vect{t}$.

The material is homogeneous and isotropic, with Lam\'e constants $\mu > 0$ and $\lambda \ge 0$. Let $\matr{\varepsilon} (\vect{v}) \defeq \frac{1}{2} (\grad \vect{v} + \grad \vect{v}^{\trans})$, $\tr \matr{\tau} \defeq \tau_{11} + \tau_{22}$, and $\dev \matr{\tau} \defeq \matr{\tau} - \frac{1}{2} (\tr \matr{\tau}) \matr{I}$, where $\matr{I}$ is the identity. The stress is $\matr{\sigma} = \Cc \matr{\varepsilon} (\vect{u})$ with the elasticity tensor $\Cc \matr{\tau} \defeq 2 \mu \matr{\tau} + \lambda (\tr \matr{\tau}) \matr{I}$, whose inverse is the compliance tensor
\begin{align} \label{eq:compl}
    \Ac \matr{\tau} \defeq \Cc^{-1} \matr{\tau} = \frac{1}{2 \mu} \dev \matr{\tau} + \frac{1}{4 (\lambda + \mu)} (\tr \matr{\tau}) \matr{I}.
\end{align}
The contact traction is $\vect{\rho} \defeq \matr{\sigma} \cdot \vect{n} \vert_{\Gamma_{\lab{C}}}$, with tension counted positive, so $\rho_{n} \le 0$ under compression.

The loading is quasi-static and applied in steps $m = 1, 2, \dots$, starting from $\vect{u}^{0} = \vect{0}$; in step $m$, the obstacle is translated by $\Delta \cfr^{m}$. Assuming small relative motion within a step, we describe the contact in step $m$ by two functions on $\Gamma_{\lab{C}}$. The first is the gap $\gfr^{m} (\vect{x})$, the distance from $\vect{x}$ to the translated obstacle along $\vect{n}$; if no part of the obstacle lies above $\vect{x}$ in the direction $\vect{n}$, $\gfr^{m} (\vect{x})$ is set to a sufficiently large constant. The second is the reference tangential displacement
\begin{align} \label{eq:wt}
    \wfr^{m}_{t} \defeq u^{m - 1}_{t} + (\Delta \cfr^{m})_{t},
\end{align}
i.e., the tangential displacement of a point of $\Gamma_{\lab{C}}$ if it sticks to the obstacle during step $m$; accordingly, $u^{m}_{t} - \wfr^{m}_{t}$ is the slip in step $m$. Coulomb's law with friction coefficient $\Ffr \ge 0$ is treated explicitly: the friction bound of step $m$ is computed from the normal contact traction of the previous step,
\begin{align} \label{eq:expl-upd}
    \sfr^{m} \defeq \Ffr \lvert \rho^{m - 1}_{n} \rvert,
\end{align}
so that each step is a Signorini problem with Tresca friction and given data.

\subsection{The single-step problem} \label{sec:model-step}

We drop the step index. Given $\vect{f}$, $\vect{g}_{\lab{N}}$, $\gfr$, $\wfr_{t}$, and $\sfr \ge 0$, the single-step problem is to find $(\vect{u}, \matr{\sigma})$ such that
\begin{empheq}[left=\empheqlbrace]{align}
    &\Ac \matr{\sigma} = \matr{\varepsilon} (\vect{u}), \quad \divg \matr{\sigma} + \vect{f} = \vect{0} & &\text{in } \Omega, \tag{S.1} \label{eq:strong-1} \\
    &\vect{u} = \vect{0} & &\text{on } \Gamma_{\lab{D}}, \tag{S.2} \label{eq:strong-2} \\
    &\matr{\sigma} \cdot \vect{n} = \vect{g}_{\lab{N}} & &\text{on } \Gamma_{\lab{N}}, \tag{S.3} \label{eq:strong-3} \\
    &u_{n} \le \gfr, \quad \rho_{n} \le 0, \quad \rho_{n} (u_{n} - \gfr) = 0 & &\text{on } \Gamma_{\lab{C}}, \tag{S.4} \label{eq:strong-4} \\
    &\lvert \rho_{t} \rvert \le \sfr, \quad \rho_{t} (u_{t} - \wfr_{t}) = - \sfr \lvert u_{t} - \wfr_{t} \rvert & &\text{on } \Gamma_{\lab{C}}. \tag{S.5} \label{eq:strong-5}
\end{empheq}
Conditions \cref{eq:strong-4} are the Signorini conditions: no penetration ($u_{n} \le \gfr$), compressive contact traction ($\rho_{n} \le 0$), and complementarity, i.e., at each point of $\Gamma_{\lab{C}}$, either $u_{n} = \gfr$ (contact) or $u_{n} < \gfr$ and $\rho_{n} = 0$ (separation). Conditions \cref{eq:strong-5} are the Tresca law: a point with $\lvert \rho_{t} \rvert < \sfr$ sticks, $u_{t} = \wfr_{t}$, and a point that slips, $u_{t} \ne \wfr_{t}$, has $\lvert \rho_{t} \rvert = \sfr$ and $\operatorname{sign} (u_{t} - \wfr_{t}) = - \operatorname{sign} (\rho_{t})$.

We use the value spaces $\Vb \defeq \Rb^{2}$, $\Mb \defeq \Rb^{2 \times 2}$, and $\Sb \defeq \{ \matr{\tau} \in \Mb : \matr{\tau}^{\trans} = \matr{\tau} \}$. For $\omega \subseteq \overline{\Omega}$, an open set or a segment, and $\Xb \in \{ \Rb, \Vb, \Mb, \Sb \}$, let $L^{2} (\omega; \Xb)$ and $H^{s} (\omega; \Xb)$, $s \ge 0$, be the usual Lebesgue and Sobolev spaces of $\Xb$-valued functions, with norms $\lVert \cdot \rVert_{\omega}$ and $\lVert \cdot \rVert_{s, \omega}$, and the $L^{2} (\omega)$ inner product $(\cdot, \cdot)_{\omega}$; we omit $\Xb = \Rb$, and we omit the subscript $\omega$ for $\omega = \Omega$.

Let
\begin{align*}
    U_{0} \defeq \{ \vect{v} \in H^{1} (\Omega; \Vb) : \vect{v} = \vect{0} \text{ on } \Gamma_{\lab{D}} \}, \qquad U^{\lab{ad}} \defeq \{ \vect{v} \in U_{0} : v_{n} \le \gfr \text{ on } \Gamma_{\lab{C}} \}
\end{align*}
be the displacement space and the admissible set, and let
\begin{align*}
    a (\vect{u}, \vect{v}) \defeq (\Cc \matr{\varepsilon} (\vect{u}), \matr{\varepsilon} (\vect{v})), \qquad \ell (\vect{v}) \defeq (\vect{f}, \vect{v}) + (\vect{g}_{\lab{N}}, \vect{v})_{\Gamma_{\lab{N}}}, \qquad j (\vect{v}) \defeq (\sfr, \lvert v_{t} - \wfr_{t} \rvert)_{\Gamma_{\lab{C}}}
\end{align*}
be the elastic bilinear form, the load functional, and the friction functional. The weak form of \sysref{eq:strong-1}{S} \cite{chouly2023finite, chouly2024lagrangian} is: find $\vect{u} \in U^{\lab{ad}}$ such that
\begin{align} \tag{V} \label{eq:vi}
    a (\vect{u}, \vect{v} - \vect{u}) + j (\vect{v}) - j (\vect{u}) \ge \ell (\vect{v} - \vect{u}), \qquad \forall \, \vect{v} \in U^{\lab{ad}}.
\end{align}
Let
\begin{align*}
    \Lambda^{\lab{ad}} \defeq \{ \vect{\eta} \in L^{2} (\Gamma_{\lab{C}}; \Vb) : \eta_{n} \le 0, \ \lvert \eta_{t} \rvert \le \sfr \}
\end{align*}
be the admissible set of contact tractions, and let $\dfr \defeq \gfr \vect{n} + \wfr_{t} \vect{t}$. The multiplier form of \cref{eq:vi} \cite{chouly2023finite, chouly2024lagrangian} reads: find $(\vect{u}, \vect{\rho}) \in U_{0} \times \Lambda^{\lab{ad}}$ such that
\begin{empheq}[left=\empheqlbrace]{align}
    &a (\vect{u}, \vect{v}) - (\vect{\rho}, \vect{v})_{\Gamma_{\lab{C}}} = \ell (\vect{v}), & &\forall \, \vect{v} \in U_{0}, \tag{L.1} \label{eq:mult-1} \\
    &(\vect{\eta} - \vect{\rho}, \vect{u} - \dfr)_{\Gamma_{\lab{C}}} \ge 0, & &\forall \, \vect{\eta} \in \Lambda^{\lab{ad}}. \tag{L.2} \label{eq:mult-2}
\end{empheq}
By \cite[Thm.~8.1]{chouly2023finite}, whose proof extends directly to nonzero $\gfr$ and $\wfr_{t}$, \cref{eq:vi} has a unique solution. If $\vect{u} \in H^{r} (\Omega; \Vb)$, $r > 3/2$, then \cref{eq:vi} is equivalent to \sysref{eq:strong-1}{S}, $\vect{\rho} \defeq \matr{\sigma} \cdot \vect{n} \vert_{\Gamma_{\lab{C}}} \in L^{2} (\Gamma_{\lab{C}}; \Vb)$, and $(\vect{u}, \vect{\rho})$ solves \sysref{eq:mult-1}{L}.

\begin{remark}[Regularity] \label[remark]{rmk:reg}
    The regularity of the solution is limited in general. For instance, at the transitions between contact and separation, the Signorini conditions produce singularities, and it is generally admitted that $H^{5/2}$ regularity cannot be exceeded \cite{moussaoui1992regularite, chouly2023finite}. Accordingly, the usual assumption is $\vect{u} \in H^{r} (\Omega; \Vb)$ with $3/2 < r < 5/2$ \cite{chouly2020hybrid}.
\end{remark}

\section{Discrete Scheme} \label{sec:disc}
\subsection{Meshes and SDG spaces} \label{sec:disc-sp}

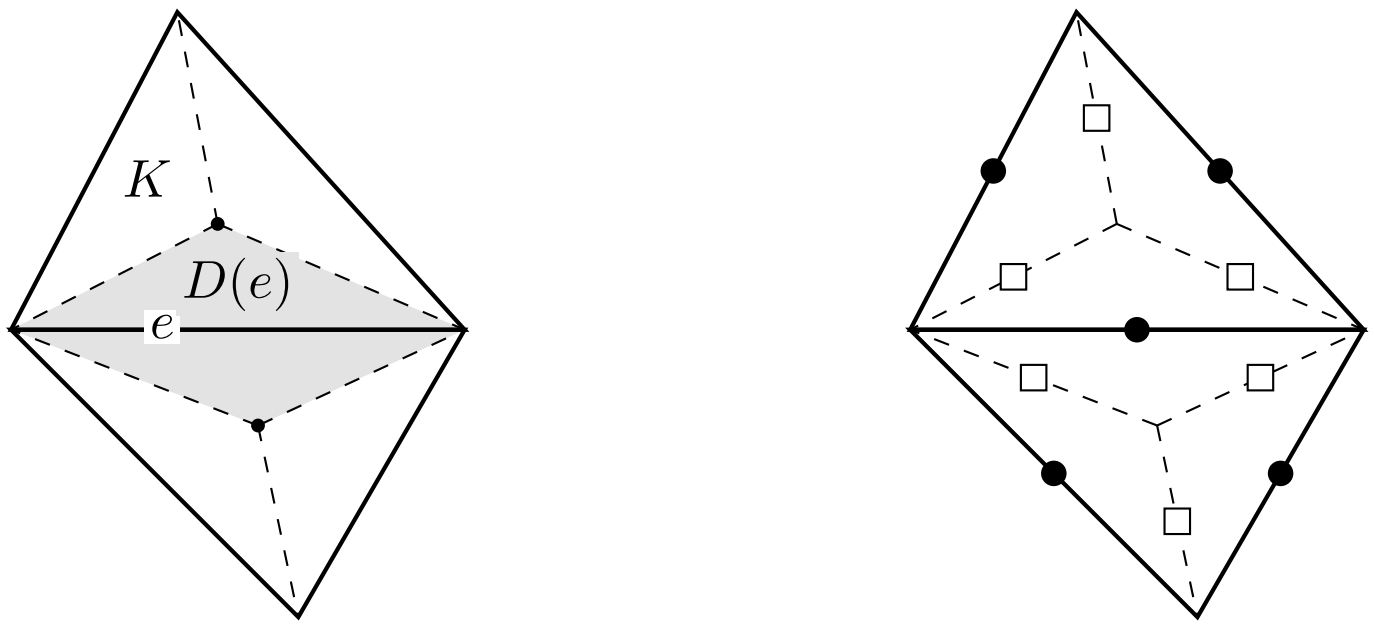
\begin{figure}[htbp]
    \centering
    \begin{tikzpicture}[scale=1.0]
        \coordinate (A) at (0,0);
        \coordinate (B) at (3,0);
        \coordinate (C) at (1.1,2.1);
        \coordinate (D) at (1.9,-1.9);
        \coordinate (b1) at (1.3667,0.7);
        \coordinate (b2) at (1.6333,-0.6333);
        \fill[gray!22] (A) -- (B) -- (b1) -- cycle;
        \fill[gray!22] (A) -- (B) -- (b2) -- cycle;
        \draw[dashed] (b1) -- (A); \draw[dashed] (b1) -- (B); \draw[dashed] (b1) -- (C);
        \draw[dashed] (b2) -- (A); \draw[dashed] (b2) -- (B); \draw[dashed] (b2) -- (D);
        \draw[thick] (A) -- (B) -- (C) -- cycle;
        \draw[thick] (A) -- (B) -- (D) -- cycle;
        \fill (b1) circle (1.3pt); \fill (b2) circle (1.3pt);
        \node[fill=white,inner sep=1pt] at (1,0.02) {\small $e$};
        \node[fill=gray!22,inner sep=1pt] at (1.5,0.30) {\small $D (e)$};
        \node at (0.90,1.00) {\small $K$};
        \node at (1.5,-2.45) {(a) primal and dual meshes};
    \end{tikzpicture}
    \hspace{1.1cm}
    \begin{tikzpicture}[scale=1.0]
        \coordinate (A) at (0,0);
        \coordinate (B) at (3,0);
        \coordinate (C) at (1.1,2.1);
        \coordinate (D) at (1.9,-1.9);
        \coordinate (b1) at (1.3667,0.7);
        \coordinate (b2) at (1.6333,-0.6333);
        \draw[dashed] (b1) -- (A); \draw[dashed] (b1) -- (B); \draw[dashed] (b1) -- (C);
        \draw[dashed] (b2) -- (A); \draw[dashed] (b2) -- (B); \draw[dashed] (b2) -- (D);
        \draw[thick] (A) -- (B) -- (C) -- cycle;
        \draw[thick] (A) -- (B) -- (D) -- cycle;
        \fill (1.5,0) circle (2.4pt);
        \fill (0.55,1.05) circle (2.4pt);
        \fill (2.05,1.05) circle (2.4pt);
        \fill (0.95,-0.95) circle (2.4pt);
        \fill (2.45,-0.95) circle (2.4pt);
        \draw[fill=white] (0.6833,0.35) +(-2.4pt,-2.4pt) rectangle +(2.4pt,2.4pt);
        \draw[fill=white] (2.1833,0.35) +(-2.4pt,-2.4pt) rectangle +(2.4pt,2.4pt);
        \draw[fill=white] (1.2333,1.4) +(-2.4pt,-2.4pt) rectangle +(2.4pt,2.4pt);
        \draw[fill=white] (0.8167,-0.3167) +(-2.4pt,-2.4pt) rectangle +(2.4pt,2.4pt);
        \draw[fill=white] (2.3167,-0.3167) +(-2.4pt,-2.4pt) rectangle +(2.4pt,2.4pt);
        \draw[fill=white] (1.7667,-1.2667) +(-2.4pt,-2.4pt) rectangle +(2.4pt,2.4pt);
        \node at (1.5,-2.45) {(b) staggered continuity};
    \end{tikzpicture}
    \caption{(a) Two primal triangles sharing the primal edge $e$ (primal edges solid) and their Alfeld splits (dual edges dashed); $K \in \Tc_{h}$ is one of the subtriangles, and the shaded region is the dual element $D (e)$. (b) Staggered continuity: $U_{h}$ is continuous across primal edges ($\bullet$), and $\Sigma_{h}$ has continuous normal components across dual edges ($\square$).}
    \label{fig:mesh}
\end{figure}

Let $\Tc^{\lab{pr}}_{h}$ be a shape-regular triangulation of $\Omega$ (the primal mesh) that resolves $\Gamma_{\lab{D}}$, $\Gamma_{\lab{N}}$, and $\Gamma_{\lab{C}}$, and let $h$ be the maximal diameter of its triangles. Its edges are the primal edges, whose set is denoted by $\Fc^{\lab{pr}}_{h}$; the sets of interior edges and of edges on $\Gamma_{\lab{D}}$, $\Gamma_{\lab{N}}$, and $\Gamma_{\lab{C}}$ are denoted by $\Fc^{\lab{pr}, \lab{o}}_{h}$, $\Fc^{\lab{D}}_{h}$, $\Fc^{\lab{N}}_{h}$, and $\Fc^{\lab{C}}_{h}$, respectively. Joining the barycenter of each $T \in \Tc^{\lab{pr}}_{h}$ to its vertices (the Alfeld split) gives the mesh $\Tc_{h}$ of subtriangles; the new edges are the dual edges $\Fc^{\lab{dl}}_{h}$, and $\Fc_{h} \defeq \Fc^{\lab{pr}}_{h} \cup \Fc^{\lab{dl}}_{h}$. For $e \in \Fc^{\lab{pr}}_{h}$, the dual element $D (e)$ is the union of the subtriangles that have $e$ as an edge; since each subtriangle has exactly one primal edge, the dual elements form a partition $\Tc^{\lab{dl}}_{h} \defeq \{ D (e) : e \in \Fc^{\lab{pr}}_{h} \}$ of $\Omega$, the dual mesh (\cref{fig:mesh}).

For $e \in \Fc_{h}$, $h_{e}$ denotes its length and $\vect{n}_{e}$ (or simply $\vect{n}$) a unit normal, fixed for interior edges and pointing outward on $\partial \Omega$. On an interior edge $e = \partial K^{+} \cap \partial K^{-}$, with $\vect{n}$ pointing from $K^{+}$ to $K^{-}$, the jump is $\jump{\phi} \vert_{e} \defeq \phi \vert_{K^{+}} - \phi \vert_{K^{-}}$; on a boundary edge, $\jump{\phi} \vert_{e} \defeq \phi$. For a set $\Mc$ of cells or edges (a subset of $\Tc_{h}$, $\Tc^{\lab{dl}}_{h}$, or $\Fc_{h}$), we write $(\cdot, \cdot)_{\Mc} \defeq \sum_{\omega \in \Mc} (\cdot, \cdot)_{\omega}$, and $\Pc_{k} (\Mc; \Xb)$ denotes the space of functions whose restriction to each $\omega \in \Mc$ is a polynomial of degree at most $k$ with values in $\Xb$. For $e \in \Fc_{h}$, the edge mean of $\phi$ is $\overline{\phi}^{\, e} \defeq h_{e}^{-1} \int_{e} \phi$, and $\pi^{0}_{h} \phi$ denotes the edgewise constant function with $(\pi^{0}_{h} \phi) \vert_{e} \defeq \overline{\phi}^{\, e}$.

Consider the SDG spaces of degree one \cite{chung2009optimal, lee2016analysis}
\begin{align*}
    U_{h} &\defeq \{ \vect{v}_{h} \in \Pc_{1} (\Tc_{h}; \Vb) : \jump{\vect{v}_{h}} \vert_{e} = \vect{0}, \ \forall \, e \in \Fc^{\lab{pr}, \lab{o}}_{h} \}, \\
    \Sigma_{h} &\defeq \{ \matr{\tau}_{h} \in \Pc_{1} (\Tc_{h}; \Mb) : \jump{\matr{\tau}_{h} \cdot \vect{n}} \vert_{e} = \vect{0}, \ \forall \, e \in \Fc^{\lab{dl}}_{h} \},
\end{align*}
where $U_{h}$ is $H^{1}$-conforming on each dual element, and $\Sigma_{h}$ is $H (\divg)$-conforming on each primal element (\cref{fig:mesh}(b)). The clamping condition and the symmetry of the stress are imposed in the subspaces
\begin{align*}
    U_{h, 0} \defeq \{ \vect{v}_{h} \in U_{h} : \vect{v}_{h} \vert_{e} = \vect{0}, \ \forall \, e \in \Fc^{\lab{D}}_{h} \}, \qquad \Sigma^{\lab{s}}_{h} \defeq \{ \matr{\tau}_{h} \in \Sigma_{h} : \matr{\tau}_{h}^{\trans} = \matr{\tau}_{h} \}.
\end{align*}
SDG spaces of higher degree are defined in the same way, but by \cref{rmk:reg}, degree one already attains the best rate permitted by the regularity of the solution.

The discrete gradient and divergence are expressed by the bilinear forms
\begin{align}
    b_{h} (\matr{\tau}_{h}, \vect{v}_{h}) &\defeq (\matr{\tau}_{h}, \grad \vect{v}_{h})_{\Tc_{h}} - (\matr{\tau}_{h} \cdot \vect{n}, \jump{\vect{v}_{h}})_{\Fc^{\lab{dl}}_{h}}, \label{eq:bh} \\
    b^{\ast}_{h} (\vect{v}_{h}, \matr{\tau}_{h}) &\defeq - (\vect{v}_{h}, \divg \matr{\tau}_{h})_{\Tc_{h}} + (\vect{v}_{h}, \jump{\matr{\tau}_{h} \cdot \vect{n}})_{\Fc^{\lab{pr}}_{h}}. \label{eq:bh-star}
\end{align}
Integration by parts on each $K \in \Tc_{h}$ gives
\begin{align} \label{eq:adj}
    b_{h} (\matr{\tau}_{h}, \vect{v}_{h}) = b^{\ast}_{h} (\vect{v}_{h}, \matr{\tau}_{h}), \qquad \forall \, \matr{\tau}_{h} \in \Sigma_{h}, \ \vect{v}_{h} \in U_{h}.
\end{align}

\subsection{The scheme} \label{sec:disc-sch}

To derive the scheme, we first write the equations that the exact solution satisfies when tested with discrete functions. Let $(\vect{u}, \matr{\sigma})$ solve \sysref{eq:strong-1}{S} with $\vect{u} \in H^{r} (\Omega; \Vb)$, $r > 3/2$; then $\matr{\sigma} \in H^{r - 1} (\Omega; \Sb)$ has $L^{2}$ traces on all edges.

\emph{Constitutive law.} Let $\matr{\tau}_{h} \in \Sigma^{\lab{s}}_{h}$. Testing $\Ac \matr{\sigma} = \matr{\varepsilon} (\vect{u})$ with $\matr{\tau}_{h}$ and using its symmetry gives $(\Ac \matr{\sigma}, \matr{\tau}_{h}) = (\grad \vect{u}, \matr{\tau}_{h})$. Since $\matr{\tau}_{h} \cdot \vect{n}$ is continuous across the dual edges, integration by parts on each $K \in \Tc_{h}$ leaves edge terms only on the primal edges: $(\grad \vect{u}, \matr{\tau}_{h}) = - (\vect{u}, \divg \matr{\tau}_{h})_{\Tc_{h}} + (\vect{u}, \jump{\matr{\tau}_{h} \cdot \vect{n}})_{\Fc^{\lab{pr}}_{h}} = b^{\ast}_{h} (\vect{u}, \matr{\tau}_{h})$. Hence
\begin{align} \label{eq:cons-1}
    (\Ac \matr{\sigma}, \matr{\tau}_{h}) - b^{\ast}_{h} (\vect{u}, \matr{\tau}_{h}) = 0, \qquad \forall \, \matr{\tau}_{h} \in \Sigma^{\lab{s}}_{h}.
\end{align}

\emph{Equilibrium.} Let $\vect{v}_{h} \in U_{h, 0}$. Since $\vect{v}_{h}$ is continuous across the interior primal edges and vanishes on $\Gamma_{\lab{D}}$, integration by parts on each $K \in \Tc_{h}$ gives $(\matr{\sigma}, \grad \vect{v}_{h})_{\Tc_{h}} = - (\divg \matr{\sigma}, \vect{v}_{h}) + (\matr{\sigma} \cdot \vect{n}, \jump{\vect{v}_{h}})_{\Fc^{\lab{dl}}_{h}} + (\matr{\sigma} \cdot \vect{n}, \vect{v}_{h})_{\Gamma_{\lab{N}} \cup \Gamma_{\lab{C}}}$. Inserting $\divg \matr{\sigma} = - \vect{f}$, $\matr{\sigma} \cdot \vect{n} = \vect{g}_{\lab{N}}$ on $\Gamma_{\lab{N}}$, and $\matr{\sigma} \cdot \vect{n} = \vect{\rho}$ on $\Gamma_{\lab{C}}$, and using \cref{eq:bh}, we obtain
\begin{align} \label{eq:cons-2}
    b_{h} (\matr{\sigma}, \vect{v}_{h}) - (\vect{\rho}, \vect{v}_{h})_{\Gamma_{\lab{C}}} = \ell (\vect{v}_{h}), \qquad \forall \, \vect{v}_{h} \in U_{h, 0}.
\end{align}
The contact and friction conditions \cref{eq:strong-4,eq:strong-5} enter the scheme only through the contact term $(\vect{\rho}, \vect{v}_{h})_{\Gamma_{\lab{C}}}$. It vanishes on the subspace
\begin{align*}
    U_{h, 00} \defeq \{ \vect{v}_{h} \in U_{h, 0} : \vect{v}_{h} \vert_{e} = \vect{0}, \ \forall \, e \in \Fc^{\lab{C}}_{h} \},
\end{align*}
which is used in \cref{sec:struct}.

\emph{Contact and friction.} We impose the discrete contact and friction conditions at finitely many contact nodes on the contact edges, with two treatments $\star \in \{ \lab{A}, \lab{G} \}$.

\begin{definition}[Contact nodes and nodal pairing] \label[definition]{def:cont-node}
    For $\star \in \{ \lab{A}, \lab{G} \}$, let $\Lambda^{\star}_{h} \subset \Pc_{1} (\Fc^{\lab{C}}_{h}; \Vb)$ be the discrete contact traction space. A contact node $\kappa$ is a degree of freedom of $\Lambda^{\star}_{h}$, i.e., a linear functional $\delta_{\kappa}$ acting on functions on one contact edge $e_{\kappa}$, together with a weight $\gamma_{\kappa} > 0$; the index set of contact nodes is denoted by $\Kc^{\star}_{h}$. The two treatments are as follows.
    \begin{itemize}
        \item \textbf{(A) edge means}: $\Lambda^{\lab{A}}_{h} \defeq \Pc_{0} (\Fc^{\lab{C}}_{h}; \Vb)$ and $\Kc^{\lab{A}}_{h} \defeq \Fc^{\lab{C}}_{h}$; each node $\kappa = e$ is a contact edge, with $\delta_{e} (\phi) \defeq \overline{\phi}^{\, e}$ and $\gamma_{e} \defeq h_{e}$.
        \item \textbf{(G) Gauss points}: $\Lambda^{\lab{G}}_{h} \defeq \Pc_{1} (\Fc^{\lab{C}}_{h}; \Vb)$ and $\Kc^{\lab{G}}_{h} \defeq \Fc^{\lab{C}}_{h} \times \{ 1, 2 \}$; each node $\kappa = (e, q)$ is one of the two Gauss points $\vect{x}_{e, 1}$, $\vect{x}_{e, 2}$ of $e$, with $\delta_{\kappa} (\phi) \defeq \phi (\vect{x}_{e, q})$ and $\gamma_{\kappa} \defeq h_{e} / 2$.
    \end{itemize}
    For a function $\phi$, we write $\phi^{\kappa} \defeq \delta_{\kappa} (\phi)$ for its nodal value, and we define the nodal pairing
    \begin{align*}
        \langle \vect{\eta}, \vect{v} \rangle_{\star} \defeq \sum_{\kappa \in \Kc^{\star}_{h}} \gamma_{\kappa} \, \vect{\eta}^{\kappa} \cdot \vect{v}^{\kappa}.
    \end{align*}
\end{definition}

In both treatments, the nodal pairing is exact on the discrete spaces:
\begin{align} \label{eq:pair}
    (\vect{\eta}_{h}, \vect{v}_{h})_{\Fc^{\lab{C}}_{h}} = \langle \vect{\eta}_{h}, \vect{v}_{h} \rangle_{\star}, \qquad \forall \, \vect{\eta}_{h} \in \Lambda^{\star}_{h}, \ \vect{v}_{h} \in U_{h}.
\end{align}
Indeed, for (A), $\vect{\eta}_{h}$ is constant on each contact edge, and for (G), $\vect{\eta}_{h} \cdot \vect{v}_{h}$ is quadratic on each contact edge and the two-point Gauss rule is exact for cubics. Thus the $L^{2}$ pairing of the traction with the displacement traces is computed node by node from the nodal values, without cross terms.

\emph{The scheme.} Let
\begin{align*}
    \Lambda^{\lab{ad}, \star}_{h} \defeq \{ \vect{\eta}_{h} \in \Lambda^{\star}_{h} : \eta_{h, n}^{\kappa} \le 0, \ \lvert \eta_{h, t}^{\kappa} \rvert \le \sfr^{\kappa}, \ \forall \, \kappa \in \Kc^{\star}_{h} \},
\end{align*}
be the discrete admissible set. Replacing the exact solution in \cref{eq:cons-1,eq:cons-2} and \cref{eq:mult-2} by discrete functions, $\Lambda^{\lab{ad}}$ by $\Lambda^{\lab{ad}, \star}_{h}$, and $(\cdot, \cdot)_{\Gamma_{\lab{C}}}$ by $\langle \cdot, \cdot \rangle_{\star}$, we obtain the scheme: find $(\matr{\sigma}_{h}, \vect{u}_{h}, \vect{\rho}_{h}) \in \Sigma^{\lab{s}}_{h} \times U_{h, 0} \times \Lambda^{\lab{ad}, \star}_{h}$ such that
\begin{empheq}[left=\empheqlbrace]{align}
    &(\Ac \matr{\sigma}_{h}, \matr{\tau}_{h}) - b^{\ast}_{h} (\vect{u}_{h}, \matr{\tau}_{h}) = 0, & &\forall \, \matr{\tau}_{h} \in \Sigma^{\lab{s}}_{h}, \tag{L$_{h}$.1} \label{eq:sch-mult-1} \\
    &b_{h} (\matr{\sigma}_{h}, \vect{v}_{h}) - \langle \vect{\rho}_{h}, \vect{v}_{h} \rangle_{\star} = \ell (\vect{v}_{h}), & &\forall \, \vect{v}_{h} \in U_{h, 0}, \tag{L$_{h}$.2} \label{eq:sch-mult-2} \\
    &\langle \vect{\eta}_{h} - \vect{\rho}_{h}, \vect{u}_{h} - \dfr \rangle_{\star} \ge 0, & &\forall \, \vect{\eta}_{h} \in \Lambda^{\lab{ad}, \star}_{h}. \tag{L$_{h}$.3} \label{eq:sch-mult-3}
\end{empheq}

\subsection{Discrete contact-friction law} \label{sec:disc-law}

\begin{proposition}[Discrete contact-friction law] \label[proposition]{prop:disc-law}
    Let $\vect{u}_{h} \in U_{h, 0}$ and $\vect{\rho}_{h} \in \Lambda^{\star}_{h}$. Then $\vect{\rho}_{h} \in \Lambda^{\lab{ad}, \star}_{h}$ and \cref{eq:sch-mult-3} hold if and only if the nodal versions of \cref{eq:strong-4,eq:strong-5} hold:
    \begin{align}
        &u_{h, n}^{\kappa} \le \gfr^{\kappa}, \quad \rho_{h, n}^{\kappa} \le 0, \quad \rho_{h, n}^{\kappa} \big( u_{h, n}^{\kappa} - \gfr^{\kappa} \big) = 0, & &\forall \, \kappa \in \Kc^{\star}_{h}, \label{eq:disc-norm} \\
        &\abs{\rho_{h, t}^{\kappa}} \le \sfr^{\kappa}, \quad \rho_{h, t}^{\kappa} \big( u_{h, t}^{\kappa} - \wfr_{t}^{\kappa} \big) = - \sfr^{\kappa} \big\lvert u_{h, t}^{\kappa} - \wfr_{t}^{\kappa} \big\rvert, & &\forall \, \kappa \in \Kc^{\star}_{h}. \label{eq:disc-tang}
    \end{align}
\end{proposition}

\begin{proof}
    Both sides contain the constraints $\rho_{h, n}^{\kappa} \le 0$ and $\abs{\rho_{h, t}^{\kappa}} \le \sfr^{\kappa}$, $\kappa \in \Kc^{\star}_{h}$, i.e., $\vect{\rho}_{h} \in \Lambda^{\lab{ad}, \star}_{h}$; we assume them and show that \cref{eq:sch-mult-3} is equivalent to the remaining conditions in \cref{eq:disc-norm,eq:disc-tang}. Since $\vect{n}$ and $\vect{t}$ are constant on each contact edge, the nodal values of $\vect{v}_{h} - \dfr$ have the normal and tangential components $v_{h, n}^{\kappa} - \gfr^{\kappa}$ and $v_{h, t}^{\kappa} - \wfr_{t}^{\kappa}$, so
    \begin{align*}
        \langle \vect{\eta}_{h} - \vect{\rho}_{h}, \vect{u}_{h} - \dfr \rangle_{\star} = \sum_{\kappa \in \Kc^{\star}_{h}} \gamma_{\kappa} \Big[ \big( \eta_{h, n}^{\kappa} - \rho_{h, n}^{\kappa} \big) \big( u_{h, n}^{\kappa} - \gfr^{\kappa} \big) + \big( \eta_{h, t}^{\kappa} - \rho_{h, t}^{\kappa} \big) \big( u_{h, t}^{\kappa} - \wfr_{t}^{\kappa} \big) \Big].
    \end{align*}
    Since the $\delta_{\kappa}$ are degrees of freedom of $\Lambda^{\star}_{h}$, the nodal values of $\vect{\eta}_{h} \in \Lambda^{\lab{ad}, \star}_{h}$ can be prescribed independently at each node, subject only to $\eta_{h, n}^{\kappa} \le 0$ and $\abs{\eta_{h, t}^{\kappa}} \le \sfr^{\kappa}$. Hence \cref{eq:sch-mult-3} holds if and only if, for every $\kappa$,
    \begin{align} \label{prf:disc-law-1}
        \big( \eta_{n} - \rho_{h, n}^{\kappa} \big) \big( u_{h, n}^{\kappa} - \gfr^{\kappa} \big) + \big( \eta_{t} - \rho_{h, t}^{\kappa} \big) \big( u_{h, t}^{\kappa} - \wfr_{t}^{\kappa} \big) \ge 0, \qquad \forall \, \eta_{n} \le 0, \ \abs{\eta_{t}} \le \sfr^{\kappa}.
    \end{align}
    Taking $\eta_{t} = \rho_{h, t}^{\kappa}$, resp., $\eta_{n} = \rho_{h, n}^{\kappa}$, splits \cref{prf:disc-law-1} into a normal and a tangential inequality. The normal one, $( \eta_{n} - \rho_{h, n}^{\kappa} ) ( u_{h, n}^{\kappa} - \gfr^{\kappa} ) \ge 0$ for all $\eta_{n} \le 0$, is equivalent to \cref{eq:disc-norm}: $\eta_{n} = 0$ and $\eta_{n} = 2 \rho_{h, n}^{\kappa}$ give $\rho_{h, n}^{\kappa} ( u_{h, n}^{\kappa} - \gfr^{\kappa} ) = 0$, and then $\eta_{n} ( u_{h, n}^{\kappa} - \gfr^{\kappa} ) \ge 0$ for all $\eta_{n} \le 0$ gives $u_{h, n}^{\kappa} \le \gfr^{\kappa}$; the converse is immediate. The tangential one is equivalent to $\rho_{h, t}^{\kappa} ( u_{h, t}^{\kappa} - \wfr_{t}^{\kappa} ) \le \min_{\abs{\eta_{t}} \le \sfr^{\kappa}} \eta_{t} ( u_{h, t}^{\kappa} - \wfr_{t}^{\kappa} ) = - \sfr^{\kappa} \abs{u_{h, t}^{\kappa} - \wfr_{t}^{\kappa}}$; since $\abs{\rho_{h, t}^{\kappa}} \le \sfr^{\kappa}$ implies $\rho_{h, t}^{\kappa} ( u_{h, t}^{\kappa} - \wfr_{t}^{\kappa} ) \ge - \sfr^{\kappa} \abs{u_{h, t}^{\kappa} - \wfr_{t}^{\kappa}}$, this inequality is equivalent to the equality in \cref{eq:disc-tang}.
\end{proof}

\section{Well-Posedness and Stability} \label{sec:struct}

This section shows that the scheme is well posed and stable uniformly in $\lambda$. The two treatments $\star \in \{ \lab{A}, \lab{G} \}$ are handled together. \Cref{sec:struct-prel} collects known material. \Cref{sec:struct-tools} provides the three ingredients of the $\lambda$-uniform bounds: the inf-sup condition on the symmetric subspace (\cref{lem:sym}), a bound of the trace of the stress (\cref{lem:tr-dev}), and the inf-sup condition for the contact pairing (\cref{lem:inf-sup-cont}).

\subsection{Preliminaries} \label{sec:struct-prel}

\emph{Constants and norms.} We write $a \lesssim b$ if $a \le C b$ with $C$ independent of $h$ and $\lambda$. We use the energy norm $\norm{\matr{\tau}}_{\Ac} \defeq (\Ac \matr{\tau}, \matr{\tau})^{1/2}$ and, for piecewise $H^{1}$ functions $\vect{v}$ ($\vect{v} \vert_{K} \in H^{1} (K; \Vb)$ for all $K \in \Tc_{h}$) and for $\vect{\eta} \in L^{2} (\Gamma_{\lab{C}}; \Vb)$, the mesh-dependent norms
\begin{align*}
    \norm{\vect{v}}_{H^{1}, h}^{2} \defeq \sum_{K \in \Tc_{h}} \norm{\grad \vect{v}}_{K}^{2} + \sum_{e \in \Fc^{\lab{dl}}_{h}} h_{e}^{-1} \norm{\jump{\vect{v}}}_{e}^{2}, \qquad \norm{\vect{\eta}}_{H^{-1/2}, h}^{2} \defeq \sum_{e \in \Fc^{\lab{C}}_{h}} h_{e} \norm{\vect{\eta}}_{e}^{2}.
\end{align*}
Since $\dev \matr{\tau}$ and $(\tr \matr{\tau}) \matr{I}$ are pointwise orthogonal and $\lambda \ge 0$, \cref{eq:compl} and the Cauchy--Schwarz inequality give, for $\matr{\tau} \in L^{2} (\Omega; \Mb)$,
\begin{gather}
    \norm{\matr{\tau}}^{2} = \norm{\dev \matr{\tau}}^{2} + \tfrac{1}{2} \norm{\tr \matr{\tau}}^{2}, \qquad \norm{\dev \matr{\tau}}^{2} \le 2 \mu \norm{\matr{\tau}}_{\Ac}^{2}, \label{eq:orth-split} \\
    \norm{\Ac \matr{\tau}}^{2} \le (2 \mu)^{-1} \norm{\matr{\tau}}_{\Ac}^{2}, \qquad \norm{\matr{\tau}}_{\Ac} \le (2 \mu)^{-1/2} \norm{\matr{\tau}}. \label{eq:compl-bd}
\end{gather}

\emph{Basic inequalities.} For $\matr{\tau}_{h} \in \Sigma_{h}$ and $\vect{v}_{h} \in U_{h}$, the discrete trace inequality $h_{e}^{1/2} \norm{\matr{\tau}_{h} \cdot \vect{n}}_{e} \lesssim \norm{\matr{\tau}_{h}}_{K}$, $e \subset \partial K$ \cite{dipietro2012mathematical}, and the Cauchy--Schwarz inequality in \cref{eq:bh} give
\begin{align} \label{eq:bh-bd}
    \abs{b_{h} (\matr{\tau}_{h}, \vect{v}_{h})} \lesssim \norm{\matr{\tau}_{h}} \norm{\vect{v}_{h}}_{H^{1}, h}.
\end{align}
Since functions in $U_{h, 0}$ vanish on $\Gamma_{\lab{D}}$ and $\abs{\Gamma_{\lab{D}}} > 0$, the Poincar\'e inequality \cite{brenner2003poincare} and the trace inequality \cite{buffa2009compact} for piecewise $H^{1}$ functions give
\begin{align} \label{eq:poinc}
    \norm{\vect{v}_{h}} + \norm{\vect{v}_{h}}_{\partial \Omega} \lesssim \norm{\vect{v}_{h}}_{H^{1}, h}, \qquad \forall \, \vect{v}_{h} \in U_{h, 0}.
\end{align}
Hence $\norm{\cdot}_{H^{1}, h}$ is a norm on $U_{h, 0}$, and
\begin{align} \label{eq:load-bd}
    \abs{\ell (\vect{v}_{h})} \lesssim \big( \norm{\vect{f}} + \norm{\vect{g}_{\lab{N}}}_{\Gamma_{\lab{N}}} \big) \norm{\vect{v}_{h}}_{H^{1}, h}, \qquad \forall \, \vect{v}_{h} \in U_{h, 0}.
\end{align}

\emph{Degrees of freedom and projection.} The degrees of freedom of $U_{h}$ and of $\Sigma_{h}$ are \cite{chung2009optimal, lee2016analysis}
\begin{align*}
    &\text{(D1)} \ (\vect{v}, \vect{\phi})_{e}, \ \vect{\phi} \in \Pc_{1} (e; \Vb), \ e \in \Fc^{\lab{pr}}_{h}; & &\text{(D2)} \ (\vect{v}, \vect{\phi})_{K}, \ \vect{\phi} \in \Pc_{0} (K; \Vb), \ K \in \Tc_{h}; \\
    &\text{(D3)} \ (\matr{\tau} \cdot \vect{n}, \vect{\phi})_{e}, \ \vect{\phi} \in \Pc_{1} (e; \Vb), \ e \in \Fc^{\lab{dl}}_{h}; & &\text{(D4)} \ (\matr{\tau}, \matr{\phi})_{K}, \ \matr{\phi} \in \Pc_{0} (K; \Mb), \ K \in \Tc_{h}.
\end{align*}
Let $\Pi^{U}_{h} : H^{1} (\Omega; \Vb) \to U_{h}$ and $\Pi^{\Sigma}_{h} : H^{s} (\Omega; \Mb) \to \Sigma_{h}$, $s > 1/2$, be the canonical projections preserving the degrees of freedom. Since $\divg \matr{\tau}_{h}$ and $\grad \vect{v}_{h}$ are piecewise constant on $\Tc_{h}$, and $\jump{\matr{\tau}_{h} \cdot \vect{n}}$ on primal edges and $\jump{\vect{v}_{h}}$ on dual edges are edgewise linear, the terms of \cref{eq:bh,eq:bh-star} only involve the moments (D1)--(D4) preserved by the projections, which gives
\begin{align} \label{eq:proj-orth}
    b^{\ast}_{h} (\vect{v} - \Pi^{U}_{h} \vect{v}, \matr{\tau}_{h}) = 0, \qquad b_{h} (\matr{\tau} - \Pi^{\Sigma}_{h} \matr{\tau}, \vect{v}_{h}) = 0, \qquad \forall \, \matr{\tau}_{h} \in \Sigma_{h}, \ \vect{v}_{h} \in U_{h}.
\end{align}
On $e \in \Fc^{\lab{pr}}_{h}$, the trace of $\Pi^{U}_{h} \vect{v}$ is the $L^{2} (e)$-projection of $\vect{v}$ onto $\Pc_{1} (e; \Vb)$; in particular, $\Pi^{U}_{h} \vect{v} = \vect{0}$ on every primal edge on which $\vect{v} = \vect{0}$. Moreover, $\Pi^{U}_{h}$ is $H^{1}$-stable \cite{lee2016analysis}:
\begin{align} \label{eq:proj-stab}
    \norm{\Pi^{U}_{h} \vect{v}}_{H^{1}, h} \lesssim \norm{\vect{v}}_{1}, \qquad \forall \, \vect{v} \in H^{1} (\Omega; \Vb).
\end{align}
\emph{Inf-sup condition.} By \cite{lee2016analysis}, there is $\beta_{0} > 0$, independent of $h$, such that
\begin{align} \label{eq:inf-sup}
    \sup_{\matr{\tau}_{h} \in \Sigma_{h} \setminus \{ \matr{0} \}} \frac{b^{\ast}_{h} (\vect{v}_{h}, \matr{\tau}_{h})}{\norm{\matr{\tau}_{h}}} \ge \beta_{0} \norm{\vect{v}_{h}}_{H^{1}, h}, \qquad \forall \, \vect{v}_{h} \in U_{h, 0}.
\end{align}

\subsection{Tools} \label{sec:struct-tools}

To transfer \cref{eq:inf-sup} to the symmetric subspace $\Sigma^{\lab{s}}_{h}$, we use the following symmetrization operator.

\begin{lemma}[Symmetrization] \label[lemma]{lem:sym}
    There is an operator $\mathcal{S}_{h} : \Sigma_{h} \to \Sigma^{\lab{s}}_{h}$ such that, for all $\matr{\tau}_{h} \in \Sigma_{h}$,
    \begin{align} \label{eq:sym}
        \norm{\mathcal{S}_{h} \matr{\tau}_{h} - \matr{\tau}_{h}} \lesssim \norm{\tau_{h, 21} - \tau_{h, 12}}, \qquad b^{\ast}_{h} (\vect{v}_{h}, \mathcal{S}_{h} \matr{\tau}_{h}) = b^{\ast}_{h} (\vect{v}_{h}, \matr{\tau}_{h}), \quad \forall \, \vect{v}_{h} \in U_{h, 0}.
    \end{align}
\end{lemma}
\begin{proof}[Sketch of proof]
    As in \cite{yang2026hybridized}, $\mathcal{S}_{h} \matr{\tau}_{h} \defeq \matr{\tau}_{h} + \curl \vect{w}_{h}$, where $\vect{w}_{h}$ is a continuous piecewise $\Pc_{2}$ field with $\divg \vect{w}_{h} = \tau_{h, 21} - \tau_{h, 12}$, given by the Scott--Vogelius pair on the Alfeld split \cite{guzman2018inf}; then $\mathcal{S}_{h} \matr{\tau}_{h}$ is symmetric, and $b^{\ast}_{h} (\vect{v}_{h}, \curl \vect{w}_{h}) = - (\vect{v}_{h}, \partial_{t} \vect{w}_{h})_{\partial \Omega}$. In \cite{yang2026hybridized}, $\vect{v}_{h}$ vanishes on all of $\partial \Omega$; here it vanishes only on $\Gamma_{\lab{D}}$, so $\vect{w}_{h}$ is required to vanish on $\Gamma_{\lab{N}} \cup \Gamma_{\lab{C}}$, which needs a correction near $\Gamma_{\lab{D}}$. The details are given in \cref{app:sym}.
\end{proof}

Replacing $\matr{\tau}_{h}$ by $\mathcal{S}_{h} \matr{\tau}_{h}$ in \cref{eq:inf-sup} and using \cref{eq:sym}, which also gives $\norm{\mathcal{S}_{h} \matr{\tau}_{h}} \lesssim \norm{\matr{\tau}_{h}}$, we obtain the inf-sup condition on the symmetric subspace: there is $\beta > 0$, independent of $h$, such that
\begin{align} \label{eq:inf-sup-sym}
        \sup_{\matr{\tau}_{h} \in \Sigma^{\lab{s}}_{h} \setminus \{ \matr{0} \}} \frac{b^{\ast}_{h} (\vect{v}_{h}, \matr{\tau}_{h})}{\norm{\matr{\tau}_{h}}} \ge \beta \norm{\vect{v}_{h}}_{H^{1}, h}, \qquad \forall \, \vect{v}_{h} \in U_{h, 0}.
\end{align}
Similarly, the symmetric projection $\Pi^{\Sigma, \lab{s}}_{h} \defeq \mathcal{S}_{h} \circ \Pi^{\Sigma}_{h}$ satisfies, for $\matr{\sigma} \in H^{s} (\Omega; \Sb)$, $s > 1/2$,
\begin{align} \label{eq:sym-proj}
        b_{h} (\matr{\sigma} - \Pi^{\Sigma, \lab{s}}_{h} \matr{\sigma}, \vect{v}_{h}) = 0, \quad \forall \, \vect{v}_{h} \in U_{h, 0}, \qquad \norm{\matr{\sigma} - \Pi^{\Sigma, \lab{s}}_{h} \matr{\sigma}} \lesssim \norm{\matr{\sigma} - \Pi^{\Sigma}_{h} \matr{\sigma}}.
\end{align}
The first property follows from \cref{eq:proj-orth,eq:adj,eq:sym}. For the second, since $\sigma_{21} = \sigma_{12}$, \cref{eq:sym} gives $\norm{\Pi^{\Sigma}_{h} \matr{\sigma} - \Pi^{\Sigma, \lab{s}}_{h} \matr{\sigma}} \lesssim \norm{(\Pi^{\Sigma}_{h} \matr{\sigma} - \matr{\sigma})_{21} - (\Pi^{\Sigma}_{h} \matr{\sigma} - \matr{\sigma})_{12}} \lesssim \norm{\matr{\sigma} - \Pi^{\Sigma}_{h} \matr{\sigma}}$; the triangle inequality concludes.

The trace of the stress is controlled by its deviatoric part and by the equilibrium tested with $U_{h, 00}$.

\begin{lemma}[Discrete tr-dev inequality] \label[lemma]{lem:tr-dev}
    For all $\matr{\tau}_{h} \in \Sigma_{h}$,
    \begin{align} \label{eq:tr-dev}
        \norm{\tr \matr{\tau}_{h}} \lesssim \norm{\dev \matr{\tau}_{h}} + \sup_{\vect{v}_{h} \in U_{h, 00} \setminus \{ \vect{0} \}} \frac{b_{h} (\matr{\tau}_{h}, \vect{v}_{h})}{\norm{\vect{v}_{h}}_{H^{1}, h}}.
    \end{align}
\end{lemma}

\begin{proof}
    Since $\abs{\Gamma_{\lab{N}}} > 0$, by \cite{baerland2017weakly} there is $\vect{w} \in H^{1} (\Omega; \Vb)$ with $\vect{w} = \vect{0}$ on $\Gamma_{\lab{D}} \cup \Gamma_{\lab{C}}$ and
    \begin{align} \label{prf:tr-dev-1}
        \divg \vect{w} = \tr \matr{\tau}_{h}, \qquad \norm{\vect{w}}_{1} \lesssim \norm{\tr \matr{\tau}_{h}};
    \end{align}
    then $\Pi^{U}_{h} \vect{w} \in U_{h, 00}$, since $\Pi^{U}_{h}$ preserves zero traces on primal edges. As in the derivation of \cref{eq:cons-1}, $(\matr{\tau}_{h}, \grad \vect{w}) = b^{\ast}_{h} (\vect{w}, \matr{\tau}_{h})$, which equals $b^{\ast}_{h} (\Pi^{U}_{h} \vect{w}, \matr{\tau}_{h}) = b_{h} (\matr{\tau}_{h}, \Pi^{U}_{h} \vect{w})$ by \cref{eq:proj-orth,eq:adj}. Moreover, $(\matr{\tau}_{h}, \grad \vect{w}) = (\dev \matr{\tau}_{h}, \grad \vect{w}) + \frac{1}{2} (\tr \matr{\tau}_{h}, \divg \vect{w})$. Hence, with $S$ the supremum in \cref{eq:tr-dev}, \cref{prf:tr-dev-1}, and \cref{eq:proj-stab},
    \begin{align*}
        \tfrac{1}{2} \norm{\tr \matr{\tau}_{h}}^{2} &= b_{h} (\matr{\tau}_{h}, \Pi^{U}_{h} \vect{w}) - (\dev \matr{\tau}_{h}, \grad \vect{w}) \le S \norm{\Pi^{U}_{h} \vect{w}}_{H^{1}, h} + \norm{\dev \matr{\tau}_{h}} \norm{\vect{w}}_{1} \\
        &\lesssim \big( S + \norm{\dev \matr{\tau}_{h}} \big) \norm{\tr \matr{\tau}_{h}};
    \end{align*}
    dividing by $\norm{\tr \matr{\tau}_{h}}$ gives \cref{eq:tr-dev}.
\end{proof}

The inf-sup condition for the contact pairing follows from a lifting of contact traces.

\begin{lemma}[Lifting of contact traces] \label[lemma]{lem:lift}
    For every $\vect{\eta}_{h} \in \Pc_{1} (\Fc^{\lab{C}}_{h}; \Vb)$ there is $\vect{v}_{h} \in U_{h, 0}$ with $\vect{v}_{h} = \vect{\eta}_{h}$ on $\Gamma_{\lab{C}}$ and all other degrees of freedom zero, and
    \begin{align} \label{eq:lift}
        \norm{\vect{v}_{h}}_{H^{1}, h}^{2} \lesssim \sum_{e \in \Fc^{\lab{C}}_{h}} h_{e}^{-1} \norm{\vect{\eta}_{h}}_{e}^{2}.
    \end{align}
    In particular, the values $\vect{v}_{h}^{\kappa}$, $\kappa \in \Kc^{\star}_{h}$, of functions $\vect{v}_{h} \in U_{h, 0}$ can be prescribed arbitrarily.
\end{lemma}

\begin{proof}
    For $e \in \Fc^{\lab{C}}_{h}$, let $K_{e} \in \Tc_{h}$ be the subtriangle with primal edge $e$, and let $\vect{v}_{e} \in U_{h, 0}$ be the function, given by the degrees of freedom of $U_{h}$, that vanishes outside $K_{e}$, equals $\vect{\eta}_{h}$ on $e$, and has zero mean on $K_{e}$. Scaling to a reference element gives $\norm{\vect{v}_{e}}_{K_{e}} \lesssim h_{e}^{1/2} \norm{\vect{\eta}_{h}}_{e}$. The jumps of $\vect{v}_{e}$ on dual edges are its traces on the dual edges of $K_{e}$; by the inverse and discrete trace inequalities \cite{dipietro2012mathematical},
    \begin{align} \label{prf:lift-1}
        \norm{\grad \vect{v}_{e}}_{K_{e}}^{2} + \sum_{e' \in \Fc^{\lab{dl}}_{h} \cap \partial K_{e}} h_{e'}^{-1} \norm{\vect{v}_{e}}_{e'}^{2} \lesssim h_{e}^{-2} \norm{\vect{v}_{e}}_{K_{e}}^{2} \lesssim h_{e}^{-1} \norm{\vect{\eta}_{h}}_{e}^{2}.
    \end{align}
    The function $\vect{v}_{h} \defeq \sum_{e \in \Fc^{\lab{C}}_{h}} \vect{v}_{e}$ equals $\vect{\eta}_{h}$ on $\Gamma_{\lab{C}}$ and has all other degrees of freedom zero; summing \cref{prf:lift-1} over $e \in \Fc^{\lab{C}}_{h}$ gives \cref{eq:lift}. For the last statement, for (A), take $\vect{\eta}_{h}$ edgewise constant with the prescribed values; for (G), choose $\vect{\eta}_{h} \vert_{e} \in \Pc_{1} (e; \Vb)$ with the prescribed values at the two Gauss points.
\end{proof}

\begin{lemma}[Inf-sup condition for the contact pairing] \label[lemma]{lem:inf-sup-cont}
    There is $\beta' > 0$, independent of $h$, such that
    \begin{align} \label{eq:inf-sup-cont}
        \sup_{\vect{v}_{h} \in U_{h, 0} \setminus \{ \vect{0} \}} \frac{\langle \vect{\eta}_{h}, \vect{v}_{h} \rangle_{\star}}{\norm{\vect{v}_{h}}_{H^{1}, h}} \ge \beta' \norm{\vect{\eta}_{h}}_{H^{-1/2}, h}, \qquad \forall \, \vect{\eta}_{h} \in \Lambda^{\star}_{h}.
    \end{align}
\end{lemma}

\begin{proof}
    Let $\vect{\eta}_{h} \in \Lambda^{\star}_{h} \setminus \{ \vect{0} \}$. Since $\Lambda^{\star}_{h} \subset \Pc_{1} (\Fc^{\lab{C}}_{h}; \Vb)$, \cref{lem:lift} gives $\vect{v}_{h} \in U_{h, 0}$ with trace $h_{e} \vect{\eta}_{h} \vert_{e}$ on each $e \in \Fc^{\lab{C}}_{h}$. By \cref{eq:pair}, $\langle \vect{\eta}_{h}, \vect{v}_{h} \rangle_{\star} = (\vect{\eta}_{h}, \vect{v}_{h})_{\Fc^{\lab{C}}_{h}} = \norm{\vect{\eta}_{h}}_{H^{-1/2}, h}^{2}$, and by \cref{eq:lift}, $\norm{\vect{v}_{h}}_{H^{1}, h} \lesssim \norm{\vect{\eta}_{h}}_{H^{-1/2}, h}$; dividing gives \cref{eq:inf-sup-cont}.
\end{proof}

\subsection{Well-posedness} \label{sec:struct-wp}

\begin{theorem}[Well-posedness] \label{thm:well-posed}
    The scheme \sysref{eq:sch-mult-1}{L$_{h}$} has a unique solution.
\end{theorem}

\begin{proof}
    \emph{Elimination of the stress.} Since $\Ac$ is symmetric positive definite by \cref{eq:compl}, for each $\vect{v}_{h} \in U_{h, 0}$ there is a unique $\matr{\sigma}_{h} (\vect{v}_{h}) \in \Sigma^{\lab{s}}_{h}$ with $(\Ac \matr{\sigma}_{h} (\vect{v}_{h}), \matr{\tau}_{h}) = b^{\ast}_{h} (\vect{v}_{h}, \matr{\tau}_{h})$ for all $\matr{\tau}_{h} \in \Sigma^{\lab{s}}_{h}$, and \cref{eq:sch-mult-1} states $\matr{\sigma}_{h} = \matr{\sigma}_{h} (\vect{u}_{h})$. Let the reduced energy form be $a_{h} (\vect{u}_{h}, \vect{v}_{h}) \defeq (\Ac \matr{\sigma}_{h} (\vect{u}_{h}), \matr{\sigma}_{h} (\vect{v}_{h}))$. By \cref{eq:adj} and the definition of $\matr{\sigma}_{h} (\vect{v}_{h})$, $b_{h} (\matr{\sigma}_{h} (\vect{u}_{h}), \vect{v}_{h}) = b^{\ast}_{h} (\vect{v}_{h}, \matr{\sigma}_{h} (\vect{u}_{h})) = a_{h} (\vect{u}_{h}, \vect{v}_{h})$, so \sysref{eq:sch-mult-1}{L$_{h}$} is equivalent to finding $(\vect{u}_{h}, \vect{\rho}_{h}) \in U_{h, 0} \times \Lambda^{\lab{ad}, \star}_{h}$ such that
    \begin{align} \label{eq:red-mult}
    \begin{aligned}
        &a_{h} (\vect{u}_{h}, \vect{v}_{h}) - \langle \vect{\rho}_{h}, \vect{v}_{h} \rangle_{\star} = \ell (\vect{v}_{h}), & &\forall \, \vect{v}_{h} \in U_{h, 0}, \\
        &\langle \vect{\eta}_{h} - \vect{\rho}_{h}, \vect{u}_{h} - \dfr \rangle_{\star} \ge 0, & &\forall \, \vect{\eta}_{h} \in \Lambda^{\lab{ad}, \star}_{h},
    \end{aligned}
    \end{align}
    with $\matr{\sigma}_{h} = \matr{\sigma}_{h} (\vect{u}_{h})$.

    \emph{Coercivity.} By \cref{eq:inf-sup-sym}, the definition of $\matr{\sigma}_{h} (\vect{v}_{h})$, and \cref{eq:compl-bd},
    \begin{align*}
        \beta \norm{\vect{v}_{h}}_{H^{1}, h} \le \sup_{\matr{\tau}_{h} \in \Sigma^{\lab{s}}_{h} \setminus \{ \matr{0} \}} \frac{(\Ac \matr{\sigma}_{h} (\vect{v}_{h}), \matr{\tau}_{h})}{\norm{\matr{\tau}_{h}}} \le \norm{\Ac \matr{\sigma}_{h} (\vect{v}_{h})} \le (2 \mu)^{-1/2} \norm{\matr{\sigma}_{h} (\vect{v}_{h})}_{\Ac},
    \end{align*}
    hence $a_{h} (\vect{v}_{h}, \vect{v}_{h}) = \norm{\matr{\sigma}_{h} (\vect{v}_{h})}_{\Ac}^{2} \ge 2 \mu \beta^{2} \norm{\vect{v}_{h}}_{H^{1}, h}^{2}$ for all $\vect{v}_{h} \in U_{h, 0}$.

    \emph{Existence.} Since $a_{h}$ is symmetric, \cref{eq:red-mult} characterizes the saddle points of
    \begin{align*}
        \mathcal{L}_{h} (\vect{v}_{h}, \vect{\eta}_{h}) \defeq \tfrac{1}{2} a_{h} (\vect{v}_{h}, \vect{v}_{h}) - \ell (\vect{v}_{h}) - \langle \vect{\eta}_{h}, \vect{v}_{h} - \dfr \rangle_{\star}
    \end{align*}
    on $U_{h, 0} \times \Lambda^{\lab{ad}, \star}_{h}$ \cite[Thm.~3.10]{haslinger1996numerical}. The set $\Lambda^{\lab{ad}, \star}_{h}$ is closed and convex and contains $\vect{0}$, and $\mathcal{L}_{h}$ is convex and continuous in $\vect{v}_{h}$ and affine in $\vect{\eta}_{h}$. By \cite[Thm.~3.9]{haslinger1996numerical}, a saddle point exists if (i) $\mathcal{L}_{h} (\vect{v}_{h}, \vect{0}) \to + \infty$ as $\norm{\vect{v}_{h}}_{H^{1}, h} \to \infty$, which follows from the coercivity and \cref{eq:load-bd}, and (ii) $\inf_{\vect{v}_{h}} \mathcal{L}_{h} (\vect{v}_{h}, \vect{\eta}_{h}) \to - \infty$ as $\norm{\vect{\eta}_{h}}_{H^{-1/2}, h} \to \infty$ in $\Lambda^{\lab{ad}, \star}_{h}$. For (ii), the minimizer $\vect{v}_{\eta}$ of $\mathcal{L}_{h} (\cdot, \vect{\eta}_{h})$ satisfies
    \begin{align} \label{prf:wp-1}
        a_{h} (\vect{v}_{\eta}, \vect{v}_{h}) = \ell (\vect{v}_{h}) + \langle \vect{\eta}_{h}, \vect{v}_{h} \rangle_{\star}, \qquad \forall \, \vect{v}_{h} \in U_{h, 0},
    \end{align}
    and the infimum is $- \frac{1}{2} a_{h} (\vect{v}_{\eta}, \vect{v}_{\eta}) + \langle \vect{\eta}_{h}, \dfr \rangle_{\star}$. By \cref{lem:inf-sup-cont}, \cref{prf:wp-1}, \cref{eq:load-bd}, and the boundedness of $a_{h}$ on $U_{h, 0}$, $\norm{\vect{\eta}_{h}}_{H^{-1/2}, h} \le C (\norm{\vect{v}_{\eta}}_{H^{1}, h} + 1)$ with $C$ independent of $\vect{\eta}_{h}$. Hence, by the coercivity, $- \frac{1}{2} a_{h} (\vect{v}_{\eta}, \vect{v}_{\eta}) \le - \mu \beta^{2} \norm{\vect{v}_{\eta}}_{H^{1}, h}^{2}$ decreases at least quadratically in $\norm{\vect{\eta}_{h}}_{H^{-1/2}, h}$, whereas $\langle \vect{\eta}_{h}, \dfr \rangle_{\star}$ grows at most linearly, as in \cite[Ex.~3.8]{haslinger1996numerical}.

    \emph{Uniqueness.} Let $(\matr{\sigma}_{h}^{i}, \vect{u}_{h}^{i}, \vect{\rho}_{h}^{i})$, $i = 1, 2$, solve \sysref{eq:sch-mult-1}{L$_{h}$}, and denote the differences by $\delta \matr{\sigma}_{h}$, $\delta \vect{u}_{h}$, and $\delta \vect{\rho}_{h}$. By \cref{eq:sch-mult-1} with $\matr{\tau}_{h} = \delta \matr{\sigma}_{h}$, \cref{eq:adj}, and \cref{eq:sch-mult-2} with $\vect{v}_{h} = \delta \vect{u}_{h}$, $\norm{\delta \matr{\sigma}_{h}}_{\Ac}^{2} = \langle \delta \vect{\rho}_{h}, \delta \vect{u}_{h} \rangle_{\star}$. Adding \cref{eq:sch-mult-3} for $i = 1$ with $\vect{\eta}_{h} = \vect{\rho}_{h}^{2}$ and for $i = 2$ with $\vect{\eta}_{h} = \vect{\rho}_{h}^{1}$ gives $\langle \delta \vect{\rho}_{h}, \delta \vect{u}_{h} \rangle_{\star} \le 0$, so $\delta \matr{\sigma}_{h} = \matr{0}$. Then \cref{eq:sch-mult-1} gives $b^{\ast}_{h} (\delta \vect{u}_{h}, \matr{\tau}_{h}) = 0$ for all $\matr{\tau}_{h} \in \Sigma^{\lab{s}}_{h}$, so $\delta \vect{u}_{h} = \vect{0}$ by \cref{eq:inf-sup-sym}, and \cref{eq:sch-mult-2} gives $\langle \delta \vect{\rho}_{h}, \vect{v}_{h} \rangle_{\star} = 0$ for all $\vect{v}_{h} \in U_{h, 0}$, so $\delta \vect{\rho}_{h} = \vect{0}$ by \cref{lem:inf-sup-cont}.
\end{proof}

\subsection{Uniform stability} \label{sec:struct-stab}

For clarity, we follow a common simplification in the literature \cite{chouly2020hybrid, chouly2023finite} and take $\gfr = 0$ and $\wfr_{t} = 0$, so that $\dfr = \vect{0}$, in the rest of the analysis.

\begin{theorem}[Uniform stability] \label{thm:stab}
    Let $(\matr{\sigma}_{h}, \vect{u}_{h}, \vect{\rho}_{h})$ solve \sysref{eq:sch-mult-1}{L$_{h}$}. Then
    \begin{align} \label{eq:stab}
        \norm{\matr{\sigma}_{h}} + \norm{\vect{u}_{h}}_{H^{1}, h} + \norm{\vect{\rho}_{h}}_{H^{-1/2}, h} \lesssim \norm{\vect{f}} + \norm{\vect{g}_{\lab{N}}}_{\Gamma_{\lab{N}}},
    \end{align}
    with a constant independent of $h$, $\lambda$, and $\sfr$.
\end{theorem}

\begin{proof}
    \emph{Energy.} By \cref{eq:sch-mult-1} with $\matr{\tau}_{h} = \matr{\sigma}_{h}$, \cref{eq:adj}, and \cref{eq:sch-mult-2} with $\vect{v}_{h} = \vect{u}_{h}$, $\norm{\matr{\sigma}_{h}}_{\Ac}^{2} = \ell (\vect{u}_{h}) + \langle \vect{\rho}_{h}, \vect{u}_{h} \rangle_{\star}$. Since $\dfr = \vect{0}$ and $\vect{0} \in \Lambda^{\lab{ad}, \star}_{h}$, \cref{eq:sch-mult-3} with $\vect{\eta}_{h} = \vect{0}$ gives $\langle \vect{\rho}_{h}, \vect{u}_{h} \rangle_{\star} \le 0$; with \cref{eq:load-bd},
    \begin{align} \label{prf:stab-1}
        \norm{\matr{\sigma}_{h}}_{\Ac}^{2} \lesssim \big( \norm{\vect{f}} + \norm{\vect{g}_{\lab{N}}}_{\Gamma_{\lab{N}}} \big) \norm{\vect{u}_{h}}_{H^{1}, h}.
    \end{align}

    \emph{Displacement.} By \cref{eq:sch-mult-1}, $\matr{\sigma}_{h} = \matr{\sigma}_{h} (\vect{u}_{h})$ in the notation of the proof of \cref{thm:well-posed}, so the coercivity shown there gives $2 \mu \beta^{2} \norm{\vect{u}_{h}}_{H^{1}, h}^{2} \le \norm{\matr{\sigma}_{h}}_{\Ac}^{2}$; with \cref{prf:stab-1},
    \begin{align} \label{prf:stab-2}
        \norm{\matr{\sigma}_{h}}_{\Ac} + \norm{\vect{u}_{h}}_{H^{1}, h} \lesssim \norm{\vect{f}} + \norm{\vect{g}_{\lab{N}}}_{\Gamma_{\lab{N}}}.
    \end{align}

    \emph{Stress.} By \cref{eq:orth-split,prf:stab-2}, $\norm{\dev \matr{\sigma}_{h}} \lesssim \norm{\vect{f}} + \norm{\vect{g}_{\lab{N}}}_{\Gamma_{\lab{N}}}$. For $\vect{v}_{h} \in U_{h, 00}$, $\vect{v}_{h}^{\kappa} = \vect{0}$ for all $\kappa$, so \cref{eq:sch-mult-2,eq:load-bd} give $b_{h} (\matr{\sigma}_{h}, \vect{v}_{h}) = \ell (\vect{v}_{h}) \lesssim \big( \norm{\vect{f}} + \norm{\vect{g}_{\lab{N}}}_{\Gamma_{\lab{N}}} \big) \norm{\vect{v}_{h}}_{H^{1}, h}$. With these two bounds, \cref{eq:tr-dev} for $\matr{\tau}_{h} = \matr{\sigma}_{h}$ and \cref{eq:orth-split} give
    \begin{align} \label{prf:stab-3}
        \norm{\matr{\sigma}_{h}} \lesssim \norm{\vect{f}} + \norm{\vect{g}_{\lab{N}}}_{\Gamma_{\lab{N}}}.
    \end{align}

    \emph{Contact traction.} By \cref{lem:inf-sup-cont}, \cref{eq:sch-mult-2}, \cref{eq:bh-bd,eq:load-bd}, and \cref{prf:stab-3},
    \begin{align*}
        \beta' \norm{\vect{\rho}_{h}}_{H^{-1/2}, h} &\le \sup_{\vect{v}_{h} \in U_{h, 0} \setminus \{ \vect{0} \}} \frac{b_{h} (\matr{\sigma}_{h}, \vect{v}_{h}) - \ell (\vect{v}_{h})}{\norm{\vect{v}_{h}}_{H^{1}, h}} \\
        &\lesssim \norm{\matr{\sigma}_{h}} + \norm{\vect{f}} + \norm{\vect{g}_{\lab{N}}}_{\Gamma_{\lab{N}}} \lesssim \norm{\vect{f}} + \norm{\vect{g}_{\lab{N}}}_{\Gamma_{\lab{N}}}.
    \end{align*}
    No step involves $\sfr$, and all constants are independent of $\lambda$.
\end{proof}

\section{Error Analysis} \label{sec:err}

We analyze the edge-mean treatment (A); the Gauss-point treatment (G) is studied numerically in \cref{sec:num}. Treatment (A) already attains the accuracy permitted by the regularity $\vect{u} \in H^{r} (\Omega; \Vb)$, $3/2 < r < 5/2$, of frictional contact problems (\cref{rmk:reg}). \Cref{sec:err-main} states the assumptions and the main result, whose proof has two steps. First, the differences between the discrete solution and the projections of the exact solution are bounded by the projection errors and by a consistency error, the only place where the contact and friction conditions enter (\cref{sec:err-disc}). Second, this error consists of products of edge means of complementary pairs,  which we bound at the optimal rate with two one-dimensional tools (\cref{sec:err-cont}). \Cref{sec:err-prf} combines the two steps.

\subsection{Assumptions and main result} \label{sec:err-main}

Let $(\vect{u}, \matr{\sigma})$ solve \sysref{eq:strong-1}{S} with $\gfr = 0$, $\wfr_{t} = 0$, and $\vect{\rho} = \matr{\sigma} \cdot \vect{n} \vert_{\Gamma_{\lab{C}}}$.

\begin{assumption}[Regularity] \label[assumption]{asm:reg}
    For some $r$ with $3/2 < r < 5/2$, $\vect{u} \in H^{r} (\Omega; \Vb)$, and $\norm{\vect{u}}_{r} + \norm{\matr{\sigma}}_{r - 1}$ is bounded independently of $\lambda$.
\end{assumption}

By the extension and trace theorems \cite[Thms.~1.4.3.1 and 1.5.1.1]{grisvard1985elliptic},
\begin{align} \label{eq:trace-bd}
    \norm{\vect{u}}_{r - 1/2, \Gamma_{\lab{C}}} \lesssim \norm{\vect{u}}_{r}, \qquad \norm{\vect{\rho}}_{r - 3/2, \Gamma_{\lab{C}}} \lesssim \norm{\matr{\sigma}}_{r - 1}.
\end{align}
Singularities at the corners of $\Omega$ and at the junctions of $\Gamma_{\lab{D}}$, $\Gamma_{\lab{N}}$, and $\Gamma_{\lab{C}}$ are not caused by frictional contact; we assume that they are absent, so that $r$ is limited only by the singularities of \cref{rmk:reg}.

\begin{assumption}[Friction bound] \label[assumption]{asm:fric-bd}
    \leavevmode
    \begin{itemize}
        \item[(F1)] $\sfr \in H^{r - 3/2} (\Gamma_{\lab{C}})$ and $\sfr \ge 0$.
        \item[(F2)] If $r > 2$: either $Z \defeq \{ \sfr = 0 \} \subset \Gamma_{\lab{C}}$ is empty, and then $N_{Z} \defeq 0$, or $Z$ has finitely many connected components (subintervals or single points), $N_{Z}$ in number, and $\sfr \le C_{Z} \operatorname{dist} (\cdot, Z)^{2 r - 4}$ on $\Gamma_{\lab{C}}$.
    \end{itemize}
\end{assumption}

For $r < 2$, (F1) admits piecewise smooth $\sfr$ with jumps, since then $r - 3/2 < 1/2$, and we set $N_{Z} C_{Z} \defeq 0$. For $r > 2$, $\sfr$ is continuous by (F1), and (F2) holds, e.g., if $\sfr \ge \sfr_{0} > 0$, so that $Z = \emptyset$, or if $\sfr$ is Lipschitz continuous and $Z$ has finitely many components, since $2 r - 4 < 1$.

\begin{theorem}[Error estimate] \label{thm:main-est}
    Let $(\matr{\sigma}_{h}, \vect{u}_{h}, \vect{\rho}_{h})$ solve \sysref{eq:sch-mult-1}{L$_{h}$} with treatment (A), and let \cref{asm:reg,asm:fric-bd} hold with $3/2 < r < 2$ or $2 < r < 5/2$. Then, with $M \defeq \norm{\vect{u}}_{r} + \norm{\matr{\sigma}}_{r - 1} + \norm{\sfr}_{r - 3/2, \Gamma_{\lab{C}}} + N_{Z} C_{Z}$,
    \begin{align}
        \norm{\matr{\sigma} - \matr{\sigma}_{h}} + \norm{\vect{u} - \vect{u}_{h}} + \norm{\vect{\rho} - \vect{\rho}_{h}}_{H^{-1/2}, h} &\lesssim h^{r - 1} M, \label{eq:main-est-1} \\
        \norm{\vect{u} - \vect{u}_{h}}_{H^{1}, h} &\lesssim h^{\min \{ r - 1, 1 \}} M, \label{eq:main-est-2}
    \end{align}
    where the hidden constants are independent of $h$, $\lambda$, and $\sfr$.
\end{theorem}

The proof is given in \cref{sec:err-prf}.

\subsection{Discrete error estimate} \label{sec:err-disc}

Subtracting \cref{eq:sch-mult-1} from \cref{eq:cons-1} and using \cref{eq:proj-orth}, and subtracting \cref{eq:sch-mult-2} from \cref{eq:cons-2} and using \cref{eq:sym-proj} and \cref{eq:pair}, give the error equations
\begin{align}
    (\Ac (\matr{\sigma} - \matr{\sigma}_{h}), \matr{\tau}_{h}) - b^{\ast}_{h} (\Pi^{U}_{h} \vect{u} - \vect{u}_{h}, \matr{\tau}_{h}) &= 0, & &\forall \, \matr{\tau}_{h} \in \Sigma^{\lab{s}}_{h}, \label{eq:err-eq-1} \\
    b_{h} (\Pi^{\Sigma, \lab{s}}_{h} \matr{\sigma} - \matr{\sigma}_{h}, \vect{v}_{h}) - (\vect{\rho} - \vect{\rho}_{h}, \vect{v}_{h})_{\Gamma_{\lab{C}}} &= 0, & &\forall \, \vect{v}_{h} \in U_{h, 0}. \label{eq:err-eq-2}
\end{align}

\emph{Error identity.} Testing \cref{eq:err-eq-1} with $\matr{\tau}_{h} = \Pi^{\Sigma, \lab{s}}_{h} \matr{\sigma} - \matr{\sigma}_{h}$, and \cref{eq:err-eq-2} with $\vect{v}_{h} = \Pi^{U}_{h} \vect{u} - \vect{u}_{h}$, which lies in $U_{h, 0}$ since $\vect{u} = \vect{0}$ on $\Gamma_{\lab{D}}$, then summing up and using \cref{eq:adj} give $(\Ac (\matr{\sigma} - \matr{\sigma}_{h}), \Pi^{\Sigma, \lab{s}}_{h} \matr{\sigma} - \matr{\sigma}_{h}) = (\vect{\rho} - \vect{\rho}_{h}, \Pi^{U}_{h} \vect{u} - \vect{u}_{h})_{\Gamma_{\lab{C}}}$.
We split $\matr{\sigma} - \matr{\sigma}_{h} = (\matr{\sigma} - \Pi^{\Sigma, \lab{s}}_{h} \matr{\sigma}) + (\Pi^{\Sigma, \lab{s}}_{h} \matr{\sigma} - \matr{\sigma}_{h})$ on the left and $\vect{\rho} - \vect{\rho}_{h} = (\vect{\rho} - \pi^{0}_{h} \vect{\rho}) + (\pi^{0}_{h} \vect{\rho} - \vect{\rho}_{h})$ on the right; since $\pi^{0}_{h} \vect{\rho} - \vect{\rho}_{h} \in \Lambda^{\lab{A}}_{h}$, \cref{eq:pair} turns the second part into a nodal pairing. This gives
\begin{align} \label{eq:err-id}
\begin{aligned}
    \norm{\Pi^{\Sigma, \lab{s}}_{h} \matr{\sigma} - \matr{\sigma}_{h}}_{\Ac}^{2} &= (\Ac (\Pi^{\Sigma, \lab{s}}_{h} \matr{\sigma} - \matr{\sigma}), \Pi^{\Sigma, \lab{s}}_{h} \matr{\sigma} - \matr{\sigma}_{h}) + (\vect{\rho} - \pi^{0}_{h} \vect{\rho}, \Pi^{U}_{h} \vect{u} - \vect{u}_{h})_{\Gamma_{\lab{C}}} \\
    &\quad + \langle \pi^{0}_{h} \vect{\rho} - \vect{\rho}_{h}, \Pi^{U}_{h} \vect{u} - \vect{u}_{h} \rangle_{\lab{A}}.
\end{aligned}
\end{align}
The second term is the projection error of the contact traction, and the last one is bounded by a consistency error; we bound them in turn.

\emph{Traction projection error.} For $e \in \Fc^{\lab{C}}_{h}$, let $K_{e} \in \Tc_{h}$ be the subtriangle with primal edge $e$. For $\vect{v}_{h} \in U_{h}$, the Poincar\'e inequality on $e$ and the discrete trace inequality on $K_{e}$ give $\norm{\vect{v}_{h} - \overline{\vect{v}_{h}}^{\, e}}_{e} \lesssim h_{e} \norm{\partial_{t} \vect{v}_{h}}_{e} \lesssim h_{e}^{1/2} \norm{\grad \vect{v}_{h}}_{K_{e}}$. As $\vect{\rho} - \overline{\vect{\rho}}^{\, e}$ has zero mean on $e$ and the $K_{e}$ are pairwise distinct, the Cauchy--Schwarz inequality gives, for all $\vect{v}_{h} \in U_{h}$,
\begin{align} \label{eq:pair-bd}
    \abs{(\vect{\rho} - \pi^{0}_{h} \vect{\rho}, \vect{v}_{h})_{\Gamma_{\lab{C}}}} = \Big\lvert \sum_{e \in \Fc^{\lab{C}}_{h}} (\vect{\rho} - \overline{\vect{\rho}}^{\, e}, \vect{v}_{h} - \overline{\vect{v}_{h}}^{\, e})_{e} \Big\rvert \lesssim \norm{\vect{\rho} - \pi^{0}_{h} \vect{\rho}}_{H^{-1/2}, h} \norm{\vect{v}_{h}}_{H^{1}, h}.
\end{align}

\emph{Consistency error.} Expanding the last term in \cref{eq:err-id} gives
\begin{align*}
    \langle \pi^{0}_{h} \vect{\rho} - \vect{\rho}_{h}, \Pi^{U}_{h} \vect{u} - \vect{u}_{h} \rangle_{\lab{A}} &= \langle \pi^{0}_{h} \vect{\rho}, \Pi^{U}_{h} \vect{u} \rangle_{\lab{A}} - \langle \pi^{0}_{h} \vect{\rho}, \vect{u}_{h} \rangle_{\lab{A}} - \langle \vect{\rho}_{h}, \Pi^{U}_{h} \vect{u} \rangle_{\lab{A}} + \langle \vect{\rho}_{h}, \vect{u}_{h} \rangle_{\lab{A}}.
\end{align*}
To bound the four terms, we use $j^{\lab{A}}_{h} (\vect{v}) \defeq \sum_{e \in \Fc^{\lab{C}}_{h}} h_{e} \, \overline{\sfr}^{\, e} \abs{\overline{v_{t}}^{\, e}}$, the edge-mean counterpart of $j$. Since the trace of $\Pi^{U}_{h} \vect{u}$ on each contact edge $e$ is the $L^{2} (e)$-projection of $\vect{u}$ onto $\Pc_{1} (e; \Vb)$ (\cref{sec:struct-prel}), the functions $\Pi^{U}_{h} \vect{u}$ and $\vect{u}$ have the same edge means; hence the first term equals $\langle \vect{\rho}, \vect{u} \rangle_{\lab{A}}$, and $j^{\lab{A}}_{h} (\Pi^{U}_{h} \vect{u}) = j^{\lab{A}}_{h} (\vect{u})$. For the second and third terms, let $\vect{\eta} \in \Lambda^{\lab{ad}, \lab{A}}_{h}$ and $\overline{v_{n}}^{\, e} \le 0$ for all $e$; since $\eta_{n}^{e} \le 0$ and $\abs{\eta_{t}^{e}} \le \overline{\sfr}^{\, e}$,
\begin{align} \label{eq:cont-ineq}
    - \langle \vect{\eta}, \vect{v} \rangle_{\lab{A}} = - \sum_{e \in \Fc^{\lab{C}}_{h}} h_{e} \big( \eta_{n}^{e} \, \overline{v_{n}}^{\, e} + \eta_{t}^{e} \, \overline{v_{t}}^{\, e} \big) \le j^{\lab{A}}_{h} (\vect{v}).
\end{align}
By \cref{eq:strong-4,eq:strong-5}, $\overline{\rho_{n}}^{\, e} \le 0$, $\overline{u_{n}}^{\, e} \le 0$, and $\abs{\overline{\rho_{t}}^{\, e}} \le \overline{\sfr}^{\, e}$, so $\pi^{0}_{h} \vect{\rho} \in \Lambda^{\lab{ad}, \lab{A}}_{h}$; by \cref{eq:disc-norm}, $\overline{u_{h, n}}^{\, e} \le 0$. Thus \cref{eq:cont-ineq} applies with $(\vect{\eta}, \vect{v}) = (\pi^{0}_{h} \vect{\rho}, \vect{u}_{h})$ and $(\vect{\rho}_{h}, \Pi^{U}_{h} \vect{u})$, and bounds the second and third terms by $j^{\lab{A}}_{h} (\vect{u}_{h})$ and $j^{\lab{A}}_{h} (\vect{u})$. For the last term, \cref{eq:disc-norm,eq:disc-tang} give $\langle \vect{\rho}_{h}, \vect{u}_{h} \rangle_{\lab{A}} = - j^{\lab{A}}_{h} (\vect{u}_{h})$. Adding the four bounds,
\begin{align} \label{eq:cons-bd}
    \langle \pi^{0}_{h} \vect{\rho} - \vect{\rho}_{h}, \Pi^{U}_{h} \vect{u} - \vect{u}_{h} \rangle_{\lab{A}} \le \mathcal{D}_{h}, \qquad \mathcal{D}_{h} \defeq \langle \vect{\rho}, \vect{u} \rangle_{\lab{A}} + j^{\lab{A}}_{h} (\vect{u}).
\end{align}
Since \cref{eq:strong-4,eq:strong-5} imply $\rho_{n} u_{n} + \rho_{t} u_{t} + \sfr \abs{u_{t}} = 0$ on $\Gamma_{\lab{C}}$, we have $(\vect{\rho}, \vect{u})_{\Gamma_{\lab{C}}} + j (\vect{u}) = 0$. Hence $\mathcal{D}_{h}$ is the consistency error:
\begin{align} \label{eq:cons-term}
    \mathcal{D}_{h} = \langle \vect{\rho}, \vect{u} \rangle_{\lab{A}} + j^{\lab{A}}_{h} (\vect{u}) - (\vect{\rho}, \vect{u})_{\Gamma_{\lab{C}}} - j (\vect{u}) = \sum_{e \in \Fc^{\lab{C}}_{h}} h_{e} \big( \overline{\vect{\rho}}^{\, e} \cdot \overline{\vect{u}}^{\, e} + \overline{\sfr}^{\, e} \abs{\overline{u_{t}}^{\, e}} \big),
\end{align}
and, by the sign conditions above, each summand is nonnegative.

\begin{lemma}[Discrete error estimate] \label[lemma]{lem:disc-err}
    With a constant independent of $h$, $\lambda$, and $\sfr$,
    \begin{align} \label{eq:disc-err}
    \begin{aligned}
        &\norm{\Pi^{U}_{h} \vect{u} - \vect{u}_{h}}_{H^{1}, h} + \norm{\Pi^{\Sigma, \lab{s}}_{h} \matr{\sigma} - \matr{\sigma}_{h}} + \norm{\pi^{0}_{h} \vect{\rho} - \vect{\rho}_{h}}_{H^{-1/2}, h} \\
        &\quad \lesssim \norm{\matr{\sigma} - \Pi^{\Sigma, \lab{s}}_{h} \matr{\sigma}} + \norm{\vect{\rho} - \pi^{0}_{h} \vect{\rho}}_{H^{-1/2}, h} + \mathcal{D}_{h}^{1/2}.
    \end{aligned}
    \end{align}
\end{lemma}

\begin{proof}
    \emph{Displacement.} By \cref{eq:inf-sup-sym}, \cref{eq:err-eq-1}, and \cref{eq:compl-bd},
    \begin{align} \label{prf:disc-err-1}
    \begin{aligned}
        \beta \norm{\Pi^{U}_{h} \vect{u} - \vect{u}_{h}}_{H^{1}, h} &\le \sup_{\matr{\tau}_{h} \in \Sigma^{\lab{s}}_{h} \setminus \{ \matr{0} \}} \frac{(\Ac (\matr{\sigma} - \matr{\sigma}_{h}), \matr{\tau}_{h})}{\norm{\matr{\tau}_{h}}} \le \norm{\Ac (\matr{\sigma} - \matr{\sigma}_{h})} \\
        &\le (2 \mu)^{-1} \norm{\matr{\sigma} - \Pi^{\Sigma, \lab{s}}_{h} \matr{\sigma}} + (2 \mu)^{-1/2} \norm{\Pi^{\Sigma, \lab{s}}_{h} \matr{\sigma} - \matr{\sigma}_{h}}_{\Ac}.
    \end{aligned}
    \end{align}

    \emph{Energy.} By \cref{eq:err-id}, the Cauchy--Schwarz inequality, \cref{eq:compl-bd}, \cref{eq:pair-bd}, \cref{prf:disc-err-1}, and \cref{eq:cons-bd},
    \begin{align*}
        \norm{\Pi^{\Sigma, \lab{s}}_{h} \matr{\sigma} - \matr{\sigma}_{h}}_{\Ac}^{2} &\lesssim \big( \norm{\matr{\sigma} - \Pi^{\Sigma, \lab{s}}_{h} \matr{\sigma}} + \norm{\vect{\rho} - \pi^{0}_{h} \vect{\rho}}_{H^{-1/2}, h} \big) \\
        &\qquad \times \big( \norm{\matr{\sigma} - \Pi^{\Sigma, \lab{s}}_{h} \matr{\sigma}} + \norm{\Pi^{\Sigma, \lab{s}}_{h} \matr{\sigma} - \matr{\sigma}_{h}}_{\Ac} \big) + \mathcal{D}_{h},
    \end{align*}
    and Young's inequality gives
    \begin{align} \label{prf:disc-err-2}
        \norm{\Pi^{\Sigma, \lab{s}}_{h} \matr{\sigma} - \matr{\sigma}_{h}}_{\Ac} \lesssim \norm{\matr{\sigma} - \Pi^{\Sigma, \lab{s}}_{h} \matr{\sigma}} + \norm{\vect{\rho} - \pi^{0}_{h} \vect{\rho}}_{H^{-1/2}, h} + \mathcal{D}_{h}^{1/2}.
    \end{align}
    With \cref{prf:disc-err-1}, this bounds the first term in \cref{eq:disc-err}.

    \emph{Stress.} For $\vect{v}_{h} \in U_{h, 00}$, \cref{eq:err-eq-2} gives $b_{h} (\Pi^{\Sigma, \lab{s}}_{h} \matr{\sigma} - \matr{\sigma}_{h}, \vect{v}_{h}) = (\vect{\rho} - \vect{\rho}_{h}, \vect{v}_{h})_{\Gamma_{\lab{C}}} = 0$. Hence \cref{eq:tr-dev} for $\matr{\tau}_{h} = \Pi^{\Sigma, \lab{s}}_{h} \matr{\sigma} - \matr{\sigma}_{h}$ and \cref{eq:orth-split} give $\norm{\Pi^{\Sigma, \lab{s}}_{h} \matr{\sigma} - \matr{\sigma}_{h}} \lesssim \norm{\dev (\Pi^{\Sigma, \lab{s}}_{h} \matr{\sigma} - \matr{\sigma}_{h})} \le (2 \mu)^{1/2} \norm{\Pi^{\Sigma, \lab{s}}_{h} \matr{\sigma} - \matr{\sigma}_{h}}_{\Ac}$, which is bounded by \cref{prf:disc-err-2}.

    \emph{Contact traction.} Let $\vect{v}_{h} \in U_{h, 0}$. Since $\pi^{0}_{h} \vect{\rho} - \vect{\rho}_{h} \in \Lambda^{\lab{A}}_{h}$, by \cref{eq:pair} and \cref{eq:err-eq-2},
    \begin{align*}
        \langle \pi^{0}_{h} \vect{\rho} - \vect{\rho}_{h}, \vect{v}_{h} \rangle_{\lab{A}} &= (\vect{\rho} - \vect{\rho}_{h}, \vect{v}_{h})_{\Gamma_{\lab{C}}} - (\vect{\rho} - \pi^{0}_{h} \vect{\rho}, \vect{v}_{h})_{\Gamma_{\lab{C}}} \\
        &= b_{h} (\Pi^{\Sigma, \lab{s}}_{h} \matr{\sigma} - \matr{\sigma}_{h}, \vect{v}_{h}) - (\vect{\rho} - \pi^{0}_{h} \vect{\rho}, \vect{v}_{h})_{\Gamma_{\lab{C}}}.
    \end{align*}
    By \cref{eq:bh-bd,eq:pair-bd}, $\abs{\langle \pi^{0}_{h} \vect{\rho} - \vect{\rho}_{h}, \vect{v}_{h} \rangle_{\lab{A}}} \lesssim \big( \norm{\Pi^{\Sigma, \lab{s}}_{h} \matr{\sigma} - \matr{\sigma}_{h}} + \norm{\vect{\rho} - \pi^{0}_{h} \vect{\rho}}_{H^{-1/2}, h} \big) \norm{\vect{v}_{h}}_{H^{1}, h}$ for all $\vect{v}_{h} \in U_{h, 0}$. With \cref{lem:inf-sup-cont} and the stress bound, this gives the bound of $\norm{\pi^{0}_{h} \vect{\rho} - \vect{\rho}_{h}}_{H^{-1/2}, h}$.

    The friction bound $\sfr$ enters only through $\mathcal{D}_{h}$, and all constants are independent of $\lambda$.
\end{proof}

\subsection{Estimate of the consistency error} \label{sec:err-cont}

We identify $\Gamma_{\lab{C}}$ with an interval of $\Rb$ by arclength, so that functions on $\Gamma_{\lab{C}}$ are functions of one variable, ${}'$ is the derivative along $\Gamma_{\lab{C}}$, and the contact edges are pairwise disjoint subintervals. For an interval $I$ and $\theta \in (0, 1)$, let
\begin{align*}
    \abs{f}_{H^{\theta} (I)}^{2} \defeq \int_{I} \int_{I} \frac{\abs{f (x) - f (y)}^{2}}{\abs{x - y}^{1 + 2 \theta}} \, \mathrm{d} x \, \mathrm{d} y
\end{align*}
be the Sobolev--Slobodeckij seminorm \cite{chouly2023finite}, and $\norm{f}_{\theta, I}^{2} \defeq \norm{f}_{I}^{2} + \abs{f}_{H^{\theta} (I)}^{2}$, $\norm{f}_{1 + \theta, I}^{2} \defeq \norm{f}_{1, I}^{2} + \abs{f'}_{H^{\theta} (I)}^{2}$ the corresponding norms, so that $\abs{f}_{H^{\theta} (I)} \le \norm{f}_{\theta, I}$ and $\abs{f'}_{H^{\theta} (I)} \le \norm{f}_{1 + \theta, I}$. We use two elementary properties:
\begin{itemize}
    \item superadditivity: $\sum_{j} \abs{f}_{H^{\theta} (I_{j})}^{2} \le \abs{f}_{H^{\theta} (I)}^{2}$ for pairwise disjoint subintervals $I_{j} \subset I$, since the sets $I_{j} \times I_{j}$ are pairwise disjoint subsets of $I \times I$;
    \item approximation by the mean: for $e \in \Fc^{\lab{C}}_{h}$,
    \begin{align} \label{eq:mean-approx}
        \norm{f - \overline{f}^{\, e}}_{e} \le h_{e}^{\theta} \abs{f}_{H^{\theta} (e)},
    \end{align}
    since $\abs{f (x) - \overline{f}^{\, e}}^{2} \le h_{e}^{-1} \int_{e} \abs{f (x) - f (y)}^{2} \, \mathrm{d} y$ by the Cauchy--Schwarz inequality and $\abs{x - y} \le h_{e}$.
\end{itemize}

By \cref{eq:cons-term}, $\mathcal{D}_{h}$ consists of products of edge means of complementary pairs, i.e., of two functions whose product vanishes on $\Gamma_{\lab{C}}$: $(\rho_{n}, u_{n})$ by \cref{eq:strong-4}, and, after a reduction in the proof of \cref{prop:cons-est}, $(\sfr \pm \rho_{t}, u_{t}^{\pm})$ by \cref{eq:strong-5}. Such products are bounded by the following lemma.

\begin{lemma}[Product of means of a complementary pair] \label[lemma]{lem:prod-est}
    Let $e \in \Fc^{\lab{C}}_{h}$, $\theta \in (0, 1)$, $a \in H^{1 + \theta} (e)$, and $b \in H^{\theta} (e)$ with $a b = 0$ a.e.\ on $e$. Then
    \begin{align} \label{eq:prod-est}
        \abs{\overline{a}^{\, e}} \, \abs{\overline{b}^{\, e}} \le h_{e}^{2 \theta} \abs{a'}_{H^{\theta} (e)} \abs{b}_{H^{\theta} (e)}.
    \end{align}
\end{lemma}

The proof is given in \cref{app:prod-est}.

For $r > 2$, the tangential part involves the $H^{\theta}$ seminorm of $(u_{t}^{+})'$, i.e., of $u_{t}'$ truncated at zeros of $u_{t}$; such truncations are bounded by the following lemma.

\begin{lemma}[Truncation at zeros] \label[lemma]{lem:trunc}
    Let $\theta \in (1/2, 1)$, let $I$ be a bounded open interval, and let $f \in H^{\theta} (I)$ and an open set $E \subset I$ satisfy $f = 0$ on $\partial E \cap I$. Then, with $\chi_{E}$ the indicator function of $E$,
    \begin{align*}
        \abs{f \chi_{E}}_{H^{\theta} (I)} \le C \abs{f}_{H^{\theta} (I)},
    \end{align*}
    with $C$ depending only on $\theta$.
\end{lemma}

The proof is given in \cref{app:trunc}.

\begin{proposition}[Consistency error] \label[proposition]{prop:cons-est}
    Let \cref{asm:reg,asm:fric-bd} hold with $3/2 < r < 2$ or $2 < r < 5/2$, and let $\theta \defeq r - 3/2$. Then
    \begin{align*}
        \mathcal{D}_{h} \lesssim h^{2 r - 2} \norm{\vect{u}}_{1 + \theta, \Gamma_{\lab{C}}} \big( \norm{\vect{\rho}}_{\theta, \Gamma_{\lab{C}}} + \norm{\sfr}_{\theta, \Gamma_{\lab{C}}} + N_{Z} C_{Z} \big).
    \end{align*}
\end{proposition}

\begin{proof}
    \emph{Normal part.} By \cref{eq:trace-bd}, $u_{n} \in H^{1 + \theta} (\Gamma_{\lab{C}})$ and $\rho_{n} \in H^{\theta} (\Gamma_{\lab{C}})$, and $\rho_{n} u_{n} = 0$ by \cref{eq:strong-4} with $\gfr = 0$. By \cref{lem:prod-est} on each $e$, the Cauchy--Schwarz inequality for the sum, and the superadditivity,
    \begin{align*}
        \sum_{e \in \Fc^{\lab{C}}_{h}} h_{e} \, \overline{\rho_{n}}^{\, e} \, \overline{u_{n}}^{\, e} \le h^{2 r - 2} \abs{u_{n}'}_{H^{\theta} (\Gamma_{\lab{C}})} \abs{\rho_{n}}_{H^{\theta} (\Gamma_{\lab{C}})}.
    \end{align*}
    It remains to bound the tangential part $\sum_{e} h_{e} \big( \overline{\rho_{t}}^{\, e} \, \overline{u_{t}}^{\, e} + \overline{\sfr}^{\, e} \abs{\overline{u_{t}}^{\, e}} \big)$.

    \emph{Tangential part.} Edges with $\overline{u_{t}}^{\, e} = 0$ do not contribute. Let $e \in \Fc^{\lab{C}}_{h}$ with $\overline{u_{t}}^{\, e} > 0$, so that the summand is $h_{e} \, \overline{u_{t}}^{\, e} \, \overline{\sfr + \rho_{t}}^{\, e}$; the case $\overline{u_{t}}^{\, e} < 0$ follows by replacing $(u_{t}, \rho_{t})$ by $(- u_{t}, - \rho_{t})$, which leaves \cref{eq:strong-5} and the summand unchanged. By \cref{eq:strong-5} with $\wfr_{t} = 0$, $\rho_{t} = - \sfr$ where $u_{t} > 0$; hence $u_{t}^{+} (\sfr + \rho_{t}) = 0$ on $e$, with $u_{t}^{\pm} \defeq \max \{ \pm u_{t}, 0 \}$. Since $\overline{u_{t}}^{\, e} \le \overline{u_{t}^{+}}^{\, e}$ and $\sfr + \rho_{t} \ge 0$, \cref{lem:prod-est} with $a = u_{t}^{+}$ and $b = \sfr + \rho_{t}$ gives, whenever $u_{t}^{+} \in H^{1 + \theta} (e)$,
    \begin{align} \label{prf:tang-cont-1}
        h_{e} \, \overline{u_{t}}^{\, e} \, \overline{\sfr + \rho_{t}}^{\, e} \le h_{e}^{2 r - 2} \abs{(u_{t}^{+})'}_{H^{\theta} (e)} \big( \abs{\rho_{t}}_{H^{\theta} (e)} + \abs{\sfr}_{H^{\theta} (e)} \big).
    \end{align}

    \emph{Case $r < 2$.} Then $\theta \in (0, 1/2)$. By \cite[Thm.~5.4.1]{runst1996sobolev}, $f \mapsto \abs{f}$ is bounded on $H^{s}$ for $0 < s < 3/2$, so $u_{t}^{\pm} = (\abs{u_{t}} \pm u_{t}) / 2 \in H^{1 + \theta} (\Gamma_{\lab{C}})$ with $\norm{u_{t}^{\pm}}_{1 + \theta, \Gamma_{\lab{C}}} \lesssim \norm{u_{t}}_{1 + \theta, \Gamma_{\lab{C}}}$. Summing \cref{prf:tang-cont-1} and its counterpart with $u_{t}^{-}$ over $e$, and using the Cauchy--Schwarz inequality and the superadditivity, we find that the tangential part is at most $h^{2 r - 2} \big( \norm{u_{t}^{+}}_{1 + \theta, \Gamma_{\lab{C}}} + \norm{u_{t}^{-}}_{1 + \theta, \Gamma_{\lab{C}}} \big) \big( \norm{\rho_{t}}_{\theta, \Gamma_{\lab{C}}} + \norm{\sfr}_{\theta, \Gamma_{\lab{C}}} \big) \lesssim h^{2 r - 2} \norm{u_{t}}_{1 + \theta, \Gamma_{\lab{C}}} \big( \norm{\rho_{t}}_{\theta, \Gamma_{\lab{C}}} + \norm{\sfr}_{\theta, \Gamma_{\lab{C}}} \big)$.

    \emph{Case $r > 2$.} Then $\theta \in (1/2, 1)$; by the Sobolev embedding \cite[Thm.~1.4.4.1]{grisvard1985elliptic}, $u_{t} \in C^{1} (\overline{\Gamma_{\lab{C}}})$ with $\max \abs{u_{t}'} \lesssim \norm{u_{t}}_{1 + \theta, \Gamma_{\lab{C}}}$, and $\rho_{t}$ and $\sfr$ are continuous. We call $z \in \Gamma_{\lab{C}}$ a transversal zero if $u_{t} (z) = 0 \ne u_{t}' (z)$, and split the edges with $\overline{u_{t}}^{\, e} > 0$, regarded as open intervals, into two classes.
    \begin{itemize}
        \item \emph{No transversal zero in $e$.} Let $E \defeq \{ x \in e : u_{t} (x) > 0 \}$. At every $x \in \partial E \cap e$, $u_{t} (x) = 0$, and hence $u_{t}' (x) = 0$, as $x$ is not a transversal zero. Therefore $u_{t}^{+} \in C^{1} (e)$ with $(u_{t}^{+})' = u_{t}' \chi_{E}$, and \cref{lem:trunc} with $I = e$ and $f = u_{t}'$ gives $\abs{(u_{t}^{+})'}_{H^{\theta} (e)} \le C \abs{u_{t}'}_{H^{\theta} (e)}$, with $C$ depending only on $\theta$. Summing \cref{prf:tang-cont-1} over these edges as in the case $r < 2$, their contribution is at most $C h^{2 r - 2} \abs{u_{t}'}_{H^{\theta} (\Gamma_{\lab{C}})} \big( \abs{\rho_{t}}_{H^{\theta} (\Gamma_{\lab{C}})} + \abs{\sfr}_{H^{\theta} (\Gamma_{\lab{C}})} \big)$.
        \item \emph{A transversal zero $z \in e$.} Near $z$, $u_{t}$ has opposite signs on the two sides of $z$, so, by \cref{eq:strong-5}, $\rho_{t} = - \sfr$ on one side and $\rho_{t} = \sfr$ on the other; by continuity, $\sfr (z) = 0$, i.e., $z \in Z$. If $e \subset Z$, then $\rho_{t} = 0$ and $\sfr + \rho_{t} = 0$ on $e$, and $e$ does not contribute.
        Otherwise, let $Z_{z}$ be the component of $Z$ that contains $z$; since $z \in e$ but $e \not\subset Z_{z}$, an endpoint of $Z_{z}$ lies in $\overline{e}$. By (F2), the components of $Z$ have at most $2 N_{Z}$ endpoints, and each point lies in at most two closed edges, so there are at most $4 N_{Z}$ such edges. On each of them, $\abs{\overline{u_{t}}^{\, e}} \le h_{e} \max \abs{u_{t}'}$, as $u_{t} (z) = 0$, and, by (F2) and $\operatorname{dist} (x, Z) \le \abs{x - z} \le h_{e}$ for $x \in e$, $\overline{\sfr + \rho_{t}}^{\, e} \le 2 \max_{e} \sfr \le 2 C_{Z} h_{e}^{2 r - 4}$. The contribution of these edges is therefore at most $8 N_{Z} C_{Z} h^{2 r - 2} \max \abs{u_{t}'}$.
    \end{itemize}
    Adding the two contributions and using $\abs{u_{t}'}_{H^{\theta} (\Gamma_{\lab{C}})} + \max \abs{u_{t}'} \lesssim \norm{u_{t}}_{1 + \theta, \Gamma_{\lab{C}}}$ bounds the tangential part.
\end{proof}

\subsection{Proof of \texorpdfstring{\cref{thm:main-est}}{the main estimate}} \label{sec:err-prf}

\begin{lemma}[Projection estimates] \label[lemma]{lem:approx}
    \begin{align*}
        \norm{\matr{\sigma} - \Pi^{\Sigma, \lab{s}}_{h} \matr{\sigma}} &\lesssim h^{r - 1} \norm{\matr{\sigma}}_{r - 1}, \\
        \norm{\vect{u} - \Pi^{U}_{h} \vect{u}} + h \norm{\vect{u} - \Pi^{U}_{h} \vect{u}}_{H^{1}, h} &\lesssim h^{\min \{ r, 2 \}} \norm{\vect{u}}_{r}, \\
        \norm{\vect{\rho} - \pi^{0}_{h} \vect{\rho}}_{H^{-1/2}, h} &\le h^{r - 1} \abs{\vect{\rho}}_{H^{r - 3/2} (\Gamma_{\lab{C}})}.
    \end{align*}
\end{lemma}

\begin{proof}
    The estimates for $\Pi^{\Sigma}_{h}$ and $\Pi^{U}_{h}$ are given in \cite{lee2016analysis}, and \cref{eq:sym-proj} transfers the first one to $\Pi^{\Sigma, \lab{s}}_{h}$. By \cref{eq:mean-approx} with $\theta = r - 3/2$, $h_{e} \norm{\vect{\rho} - \overline{\vect{\rho}}^{\, e}}_{e}^{2} \le h_{e}^{2 r - 2} \abs{\vect{\rho}}_{H^{\theta} (e)}^{2}$; summing over $e \in \Fc^{\lab{C}}_{h}$ and using the superadditivity gives the last estimate.
\end{proof}

\begin{proof}[Proof of \cref{thm:main-est}]
    By \cref{prop:cons-est} and \cref{eq:trace-bd}, $\mathcal{D}_{h} \lesssim h^{2 r - 2} M^{2}$. Hence \cref{lem:disc-err,lem:approx} give
    \begin{align} \label{prf:main-est-1}
        \norm{\Pi^{U}_{h} \vect{u} - \vect{u}_{h}}_{H^{1}, h} + \norm{\Pi^{\Sigma, \lab{s}}_{h} \matr{\sigma} - \matr{\sigma}_{h}} + \norm{\pi^{0}_{h} \vect{\rho} - \vect{\rho}_{h}}_{H^{-1/2}, h} \lesssim h^{r - 1} M.
    \end{align}
    The estimates \cref{eq:main-est-1,eq:main-est-2} follow from \cref{prf:main-est-1}, \cref{lem:approx}, and $\norm{\Pi^{U}_{h} \vect{u} - \vect{u}_{h}} \lesssim \norm{\Pi^{U}_{h} \vect{u} - \vect{u}_{h}}_{H^{1}, h}$ by \cref{eq:poinc}. All constants are independent of $h$, $\lambda$, and $\sfr$.
\end{proof}

\section{Numerical Experiments} \label{sec:num}

The experiments test the convergence rates of treatments (A) and (G), the robustness in $\lambda$, and the exact discrete contact-friction law (\cref{prop:disc-law}), on two examples: a smooth manufactured solution (\cref{sec:num-mms}), for which the rates of (A) can be compared with \cref{thm:main-est}, and a Hertz-type problem with partial slip (\cref{sec:num-hc}), whose solution is singular.

The meshes are uniform: $\Omega$ is divided into squares of side $h \defeq 1 / N$, each cut along a diagonal into two primal triangles, and $\Tc_{h}$ is the Alfeld split of this primal mesh. We use $N \in \{ 8, 16, 32, 64, 128 \}$ in \cref{sec:num-mms} and $N \in \{ 8, 16, 32, 64 \}$ in \cref{sec:num-hc}, and compute the rates from the errors on the two finest meshes. We take $\mu = 1$ and $\lambda \in \{ 1, 10^{4}, 10^{8} \}$; the errors for $\lambda = 10^{8}$ agree with those for $\lambda = 10^{4}$ to three digits and are not shown. The scheme is solved by a primal-dual active-set method \cite{hueber2008primaldual}, with each linear step hybridized as in \cite{yang2026hybridized}; see \cref{app:hyb}.

\subsection{Smooth manufactured solution} \label{sec:num-mms}

Let $\Omega = (0, 1)^{2}$, with $\Gamma_{\lab{C}} = (0, 1) \times \{ 0 \}$, $\Gamma_{\lab{N}} = \{ 0, 1 \} \times (0, 1)$, and $\Gamma_{\lab{D}} = (0, 1) \times \{ 1 \}$; on $\Gamma_{\lab{C}}$, $\vect{n} = (0, - 1)$ and $\vect{t} = (1, 0)$, so that $u_{n} = - u_{2}$, $u_{t} = u_{1}$, $\rho_{n} = \sigma_{22}$, and $\rho_{t} = - \sigma_{12}$. For a scalar function $\psi$, $\curl \psi \defeq (- \partial_{2} \psi, \partial_{1} \psi)$. With $x_{\lab{s}} = 0.3$ and $x_{\lab{l}} = 0.7$, let
\begin{align} \label{eq:mms}
    \xi (x) \defeq \big( (x_{\lab{l}} - x)^{+} \big)^{4}, \qquad \psi (x, y) \defeq - (1 - y)^{2} \, \xi (x), \qquad \vect{u} \defeq \curl \psi + \frac{1}{\lambda} \grad \psi.
\end{align}
The body force $\vect{f}$ and the traction $\vect{g}_{\lab{N}}$ are computed from $\vect{u}$, and $\vect{u} = \vect{0}$ on $\Gamma_{\lab{D}}$. On $\Gamma_{\lab{C}}$,
\begin{align*}
    &u_{n} = \xi' - \frac{2}{\lambda} \xi, & &u_{t} = - 2 \xi - \frac{1}{\lambda} \xi', \\
    &\rho_{n} = 4 \mu \xi' - (\xi'' + 2 \xi) - \frac{4 \mu}{\lambda} \xi, & &\rho_{t} = \mu \Big( \xi'' - 2 \xi - \frac{4}{\lambda} \xi' \Big).
\end{align*}
For all $\lambda$, $\rho_{n} < 0 < \rho_{t}$ on $(0, x_{\lab{l}})$, and $\vect{u} = \vect{0}$, $\vect{\rho} = \vect{0}$ on $(x_{\lab{l}}, 1)$. The data on $\Gamma_{\lab{C}}$ are
\begin{align*}
    \gfr \defeq u_{n} + 2 \big( (x - x_{\lab{l}})^{+} \big)^{5/2}, \quad
    \sfr \defeq \rho_{t} + \big( (x_{\lab{s}} - x)^{+} \big)^{3/2}, \quad
    \wfr_{t} \defeq u_{t} + 2 \big( (x - x_{\lab{s}})^{+} \big)^{5/2}.
\end{align*}
Then \cref{eq:strong-4,eq:strong-5} hold, with stick on $(0, x_{\lab{s}})$, slip on $(x_{\lab{s}}, x_{\lab{l}})$, and separation on $(x_{\lab{l}}, 1)$. Since $\lambda \divg \vect{u} = \Delta \psi$, the stress $\matr{\sigma} = 2 \mu \matr{\varepsilon} (\vect{u}) + (\Delta \psi) \matr{I}$, the loads, and the data are bounded uniformly in $\lambda$, while $\divg \vect{u} \ne 0$, so the test is sensitive to locking. As $\xi \in C^{3}$, $\vect{u} \in H^{3} (\Omega; \Vb)$; \cref{asm:reg,asm:fric-bd} hold with $r$ arbitrarily close to $5/2$, and \cref{thm:main-est} gives the rate $h^{3/2 - \epsilon}$ for (A).

\begin{table}[htbp]
    \centering
    \caption{Smooth manufactured solution (\cref{sec:num-mms}): errors and rates of treatment (A).}
    \label{tab:mms-a}
    \footnotesize
    \setlength{\tabcolsep}{3.5pt}
    \begin{tabular}{lcccccc c}
        \toprule
        & & \multicolumn{5}{c}{$h$} & \\
        \cmidrule(lr){3-7}
        Error & $\lambda$ & $1/8$ & $1/16$ & $1/32$ & $1/64$ & $1/128$ & Rate \\
        \midrule
        \multirow{2}{*}{$\norm{\matr{\sigma} - \matr{\sigma}_{h}}$} & $1$ & $3.58 \times 10^{-1}$ & $1.26 \times 10^{-1}$ & $4.43 \times 10^{-2}$ & $1.55 \times 10^{-2}$ & $5.47 \times 10^{-3}$ & 1.51 \\
        & $10^{4}$ & $2.38 \times 10^{-1}$ & $8.55 \times 10^{-2}$ & $3.03 \times 10^{-2}$ & $1.07 \times 10^{-2}$ & $3.78 \times 10^{-3}$ & 1.50 \\
        \midrule
        \multirow{2}{*}{$\norm{\vect{u} - \vect{u}_{h}}$} & $1$ & $1.15 \times 10^{-2}$ & $2.14 \times 10^{-3}$ & $4.20 \times 10^{-4}$ & $8.67 \times 10^{-5}$ & $2.03 \times 10^{-5}$ & 2.09 \\
        & $10^{4}$ & $5.46 \times 10^{-3}$ & $1.03 \times 10^{-3}$ & $1.98 \times 10^{-4}$ & $4.09 \times 10^{-5}$ & $9.30 \times 10^{-6}$ & 2.14 \\
        \midrule
        \multirow{2}{*}{$\norm{\vect{u} - \vect{u}_{h}}_{H^{1}, h}$} & $1$ & $6.32 \times 10^{-1}$ & $2.38 \times 10^{-1}$ & $9.10 \times 10^{-2}$ & $3.65 \times 10^{-2}$ & $1.56 \times 10^{-2}$ & 1.23 \\
        & $10^{4}$ & $3.06 \times 10^{-1}$ & $1.23 \times 10^{-1}$ & $5.07 \times 10^{-2}$ & $2.19 \times 10^{-2}$ & $9.93 \times 10^{-3}$ & 1.14 \\
        \midrule
        \multirow{2}{*}{$\norm{\vect{\rho} - \vect{\rho}_{h}}_{H^{-1/2}, h}$} & $1$ & $3.20 \times 10^{-1}$ & $1.13 \times 10^{-1}$ & $4.00 \times 10^{-2}$ & $1.41 \times 10^{-2}$ & $4.99 \times 10^{-3}$ & 1.50 \\
        & $10^{4}$ & $2.45 \times 10^{-1}$ & $8.68 \times 10^{-2}$ & $3.06 \times 10^{-2}$ & $1.08 \times 10^{-2}$ & $3.81 \times 10^{-3}$ & 1.50 \\
        \bottomrule
    \end{tabular}
\end{table}

\begin{table}[htbp]
    \centering
    \caption{Smooth manufactured solution (\cref{sec:num-mms}): errors and rates of treatment (G).}
    \label{tab:mms-g}
    \footnotesize
    \setlength{\tabcolsep}{3.5pt}
    \begin{tabular}{lcccccc c}
        \toprule
        & & \multicolumn{5}{c}{$h$} & \\
        \cmidrule(lr){3-7}
        Error & $\lambda$ & $1/8$ & $1/16$ & $1/32$ & $1/64$ & $1/128$ & Rate \\
        \midrule
        \multirow{2}{*}{$\norm{\matr{\sigma} - \matr{\sigma}_{h}}$} & $1$ & $4.69 \times 10^{-2}$ & $1.26 \times 10^{-2}$ & $3.27 \times 10^{-3}$ & $8.32 \times 10^{-4}$ & $2.09 \times 10^{-4}$ & 1.99 \\
        & $10^{4}$ & $3.97 \times 10^{-2}$ & $1.08 \times 10^{-2}$ & $2.82 \times 10^{-3}$ & $7.19 \times 10^{-4}$ & $1.81 \times 10^{-4}$ & 1.99 \\
        \midrule
        \multirow{2}{*}{$\norm{\vect{u} - \vect{u}_{h}}$} & $1$ & $2.24 \times 10^{-3}$ & $4.55 \times 10^{-4}$ & $1.03 \times 10^{-4}$ & $2.49 \times 10^{-5}$ & $6.17 \times 10^{-6}$ & 2.02 \\
        & $10^{4}$ & $1.43 \times 10^{-3}$ & $3.09 \times 10^{-4}$ & $7.19 \times 10^{-5}$ & $1.75 \times 10^{-5}$ & $4.36 \times 10^{-6}$ & 2.01 \\
        \midrule
        \multirow{2}{*}{$\norm{\vect{u} - \vect{u}_{h}}_{H^{1}, h}$} & $1$ & $2.18 \times 10^{-1}$ & $1.03 \times 10^{-1}$ & $5.05 \times 10^{-2}$ & $2.50 \times 10^{-2}$ & $1.25 \times 10^{-2}$ & 1.00 \\
        & $10^{4}$ & $1.49 \times 10^{-1}$ & $7.22 \times 10^{-2}$ & $3.56 \times 10^{-2}$ & $1.77 \times 10^{-2}$ & $8.83 \times 10^{-3}$ & 1.00 \\
        \midrule
        \multirow{2}{*}{$\norm{\vect{\rho} - \vect{\rho}_{h}}_{H^{-1/2}, h}$} & $1$ & $2.34 \times 10^{-2}$ & $4.50 \times 10^{-3}$ & $8.47 \times 10^{-4}$ & $1.55 \times 10^{-4}$ & $2.78 \times 10^{-5}$ & 2.48 \\
        & $10^{4}$ & $2.42 \times 10^{-2}$ & $4.70 \times 10^{-3}$ & $8.63 \times 10^{-4}$ & $1.55 \times 10^{-4}$ & $2.78 \times 10^{-5}$ & 2.49 \\
        \bottomrule
    \end{tabular}
\end{table}

\emph{Observations} (\cref{tab:mms-a,tab:mms-g}). For (A), the rates agree with \cref{thm:main-est}: about $1.5$ for the stress and the contact traction, and at least $1$ for the displacement in the discrete $H^{1}$ norm; the displacement in $L^{2}$ converges at a rate of about $2$, higher than predicted, which might follow from a duality argument. For (G), the rates are about $2$ for the stress and the displacement in $L^{2}$, $1$ for the displacement in the discrete $H^{1}$ norm, and $2.5$ for the contact traction. Hence, for this smooth solution, (G) attains higher rates than (A) for the stress and the contact traction, and smaller errors in all quantities. For both treatments, the errors for $\lambda = 10^{4}$ are comparable to those for $\lambda = 1$.

\subsection{Hertz-type problem with partial slip} \label{sec:num-hc}

This example follows the setting of \cref{fig:setting}: a rigid cylinder is first pressed into the body and then dragged tangentially, in two steps of the incremental problem of \cref{sec:model-incr}. In the second step, the body sticks to the cylinder near the center of the contact zone and slips near its ends.

\emph{Setting.} Let $\Omega = (- 1, 1) \times (0, 1)$, with $\Gamma_{\lab{D}} = (- 1, 1) \times \{ 0 \}$, $\Gamma_{\lab{C}} = (- 1/2, 1/2) \times \{ 1 \}$, and $\Gamma_{\lab{N}} = \partial \Omega \setminus \overline{\Gamma_{\lab{D}} \cup \Gamma_{\lab{C}}}$; on $\Gamma_{\lab{C}}$, $\vect{n} = (0, 1)$ and $\vect{t} = (1, 0)$, so that $u_{n} = u_{2}$, $u_{t} = u_{1}$, $\rho_{n} = \sigma_{22}$, and $\rho_{t} = \sigma_{12}$. There are no loads: $\vect{f} = \vect{0}$ and $\vect{g}_{\lab{N}} = \vect{0}$. The obstacle is a rigid cylinder of radius $R = 1$, which touches $\Gamma_{\lab{C}}$ at $(0, 1)$ before the loading. It is translated by $\Delta \cfr^{1} = (0, - \delta)$ in step $1$ (pressing) and by $\Delta \cfr^{2} = (d, 0)$ in step $2$ (dragging), with $\delta = 0.08$ and $d = 0.04$; the friction coefficient is $\Ffr = 0.3$. The gaps on $\Gamma_{\lab{C}}$ are
\begin{align*}
    \gfr^{1} (x) = R - \delta - \sqrt{R^{2} - x^{2}}, \qquad \gfr^{2} (x) = R - \delta - \sqrt{R^{2} - (x - d)^{2}}.
\end{align*}
Since $\vect{u}^{0} = \vect{0}$, \cref{eq:wt,eq:expl-upd} give $\wfr^{1}_{t} = 0$ and $\sfr^{1} = 0$, i.e., step $1$ is frictionless, and $\wfr^{2}_{t} = u^{1}_{t} + d$, $\sfr^{2} = \Ffr \abs{\rho^{1}_{n}}$; in particular, $\sfr^{2}$ vanishes outside the contact zone of step $1$. In the computation, the data of step $2$ are taken from the discrete solution of step $1$ at the contact nodes, $\wfr^{2, \kappa}_{t} = u^{1, \kappa}_{h, t} + d$ and $\sfr^{2, \kappa} = \Ffr \abs{\rho^{1, \kappa}_{h, n}}$.

\emph{Reference solution.} The solution is singular at the transitions of the contact and friction states (\cref{rmk:reg}). The errors in \cref{tab:hc-a,tab:hc-g} are those of step $2$, computed against a reference solution $(\matr{\sigma}_{\lab{ref}}, \vect{u}_{\lab{ref}}, \vect{\rho}_{\lab{ref}})$ obtained with the same treatment and the same $\lambda$, through both steps, on the mesh with $N = 256$.

\begin{table}[htbp]
    \centering
    \caption{Hertz-type problem (\cref{sec:num-hc}), step $2$: errors with respect to the reference solution and rates of treatment (A).}
    \label{tab:hc-a}
    \footnotesize
    \setlength{\tabcolsep}{4pt}
    \begin{tabular}{lccccc c}
        \toprule
        & & \multicolumn{4}{c}{$h$} & \\
        \cmidrule(lr){3-6}
        Error & $\lambda$ & $1/8$ & $1/16$ & $1/32$ & $1/64$ & Rate \\
        \midrule
        \multirow{2}{*}{$\norm{\matr{\sigma} - \matr{\sigma}_{h}}$} & $1$ & $1.39 \times 10^{-2}$ & $6.10 \times 10^{-3}$ & $2.53 \times 10^{-3}$ & $1.00 \times 10^{-3}$ & 1.33 \\
        & $10^{4}$ & $2.65 \times 10^{-2}$ & $1.12 \times 10^{-2}$ & $5.87 \times 10^{-3}$ & $3.05 \times 10^{-3}$ & 0.95 \\
        \midrule
        \multirow{2}{*}{$\norm{\vect{u} - \vect{u}_{h}}$} & $1$ & $5.20 \times 10^{-4}$ & $1.13 \times 10^{-4}$ & $2.84 \times 10^{-5}$ & $6.03 \times 10^{-6}$ & 2.24 \\
        & $10^{4}$ & $8.11 \times 10^{-4}$ & $1.40 \times 10^{-4}$ & $3.92 \times 10^{-5}$ & $1.32 \times 10^{-5}$ & 1.57 \\
        \midrule
        \multirow{2}{*}{$\norm{\vect{u} - \vect{u}_{h}}_{H^{1}, h}$} & $1$ & $2.51 \times 10^{-2}$ & $1.26 \times 10^{-2}$ & $6.37 \times 10^{-3}$ & $3.09 \times 10^{-3}$ & 1.05 \\
        & $10^{4}$ & $3.29 \times 10^{-2}$ & $1.79 \times 10^{-2}$ & $9.51 \times 10^{-3}$ & $4.98 \times 10^{-3}$ & 0.94 \\
        \midrule
        \multirow{2}{*}{$\norm{\vect{\rho} - \vect{\rho}_{h}}_{H^{-1/2}, h}$} & $1$ & $1.75 \times 10^{-2}$ & $7.40 \times 10^{-3}$ & $2.93 \times 10^{-3}$ & $1.05 \times 10^{-3}$ & 1.49 \\
        & $10^{4}$ & $2.94 \times 10^{-2}$ & $9.90 \times 10^{-3}$ & $4.24 \times 10^{-3}$ & $1.49 \times 10^{-3}$ & 1.51 \\
        \bottomrule
    \end{tabular}
\end{table}

\begin{table}[htbp]
    \centering
    \caption{Hertz-type problem (\cref{sec:num-hc}), step $2$: errors with respect to the reference solution and rates of treatment (G).}
    \label{tab:hc-g}
    \footnotesize
    \setlength{\tabcolsep}{4pt}
    \begin{tabular}{lccccc c}
        \toprule
        & & \multicolumn{4}{c}{$h$} & \\
        \cmidrule(lr){3-6}
        Error & $\lambda$ & $1/8$ & $1/16$ & $1/32$ & $1/64$ & Rate \\
        \midrule
        \multirow{2}{*}{$\norm{\matr{\sigma} - \matr{\sigma}_{h}}$} & $1$ & $1.16 \times 10^{-2}$ & $4.98 \times 10^{-3}$ & $2.04 \times 10^{-3}$ & $8.30 \times 10^{-4}$ & 1.30 \\
        & $10^{4}$ & $2.31 \times 10^{-2}$ & $1.02 \times 10^{-2}$ & $5.38 \times 10^{-3}$ & $2.92 \times 10^{-3}$ & 0.88 \\
        \midrule
        \multirow{2}{*}{$\norm{\vect{u} - \vect{u}_{h}}$} & $1$ & $3.32 \times 10^{-4}$ & $8.13 \times 10^{-5}$ & $1.95 \times 10^{-5}$ & $4.91 \times 10^{-6}$ & 1.99 \\
        & $10^{4}$ & $5.83 \times 10^{-4}$ & $1.31 \times 10^{-4}$ & $3.59 \times 10^{-5}$ & $1.26 \times 10^{-5}$ & 1.51 \\
        \midrule
        \multirow{2}{*}{$\norm{\vect{u} - \vect{u}_{h}}_{H^{1}, h}$} & $1$ & $2.58 \times 10^{-2}$ & $1.29 \times 10^{-2}$ & $6.44 \times 10^{-3}$ & $3.07 \times 10^{-3}$ & 1.07 \\
        & $10^{4}$ & $3.54 \times 10^{-2}$ & $1.80 \times 10^{-2}$ & $9.53 \times 10^{-3}$ & $4.96 \times 10^{-3}$ & 0.94 \\
        \midrule
        \multirow{2}{*}{$\norm{\vect{\rho} - \vect{\rho}_{h}}_{H^{-1/2}, h}$} & $1$ & $1.01 \times 10^{-2}$ & $3.60 \times 10^{-3}$ & $1.18 \times 10^{-3}$ & $4.54 \times 10^{-4}$ & 1.38 \\
        & $10^{4}$ & $1.38 \times 10^{-2}$ & $5.53 \times 10^{-3}$ & $2.09 \times 10^{-3}$ & $6.78 \times 10^{-4}$ & 1.62 \\
        \bottomrule
    \end{tabular}
\end{table}

\begin{figure}[htbp]
    \centering
    \begin{subfigure}[t]{0.48\textwidth}
        \centering
        \includegraphics[width=\textwidth]{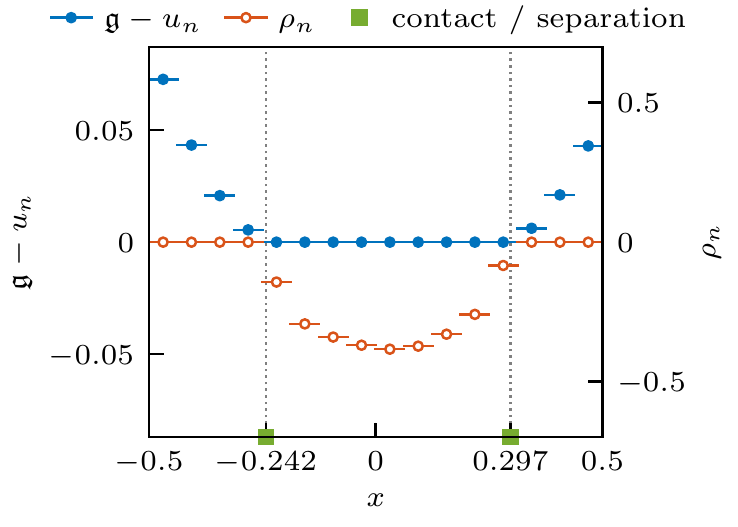}
        \caption{Contact, $\lambda = 1$}
    \end{subfigure}
    \hfill
    \begin{subfigure}[t]{0.48\textwidth}
        \centering
        \includegraphics[width=\textwidth]{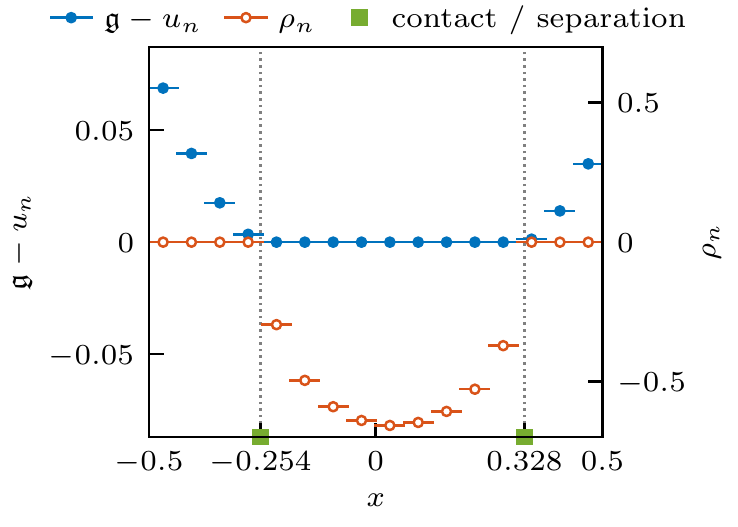}
        \caption{Contact, $\lambda = 10^{4}$}
    \end{subfigure}\\[1ex]
    \begin{subfigure}[t]{0.48\textwidth}
        \centering
        \includegraphics[width=\textwidth]{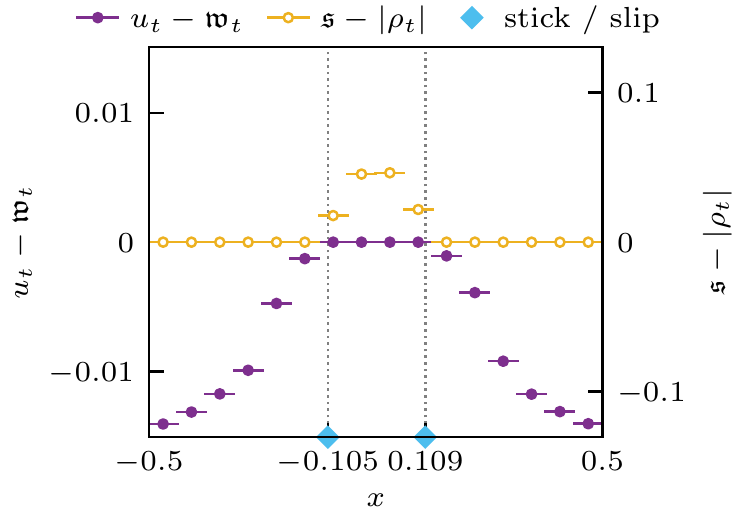}
        \caption{Friction, $\lambda = 1$}
    \end{subfigure}
    \hfill
    \begin{subfigure}[t]{0.48\textwidth}
        \centering
        \includegraphics[width=\textwidth]{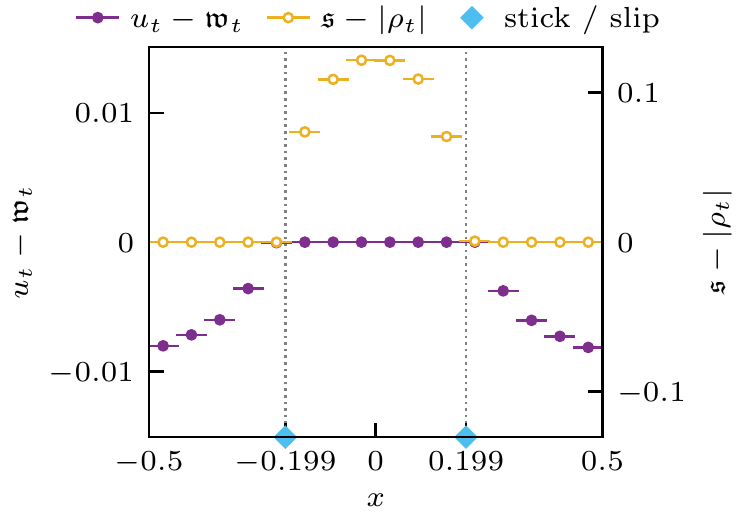}
        \caption{Friction, $\lambda = 10^{4}$}
    \end{subfigure}
    \caption{Discrete contact and friction conditions at the contact nodes for the Hertz-type problem (\cref{sec:num-hc}) in step $2$, computed with treatment (A) and $N = 16$. Dotted lines mark the transitions of the reference solution.}
    \label{fig:hc-law-a}
\end{figure}

\begin{figure}[htbp]
    \centering
    \begin{subfigure}[t]{0.48\textwidth}
        \centering
        \includegraphics[width=\textwidth]{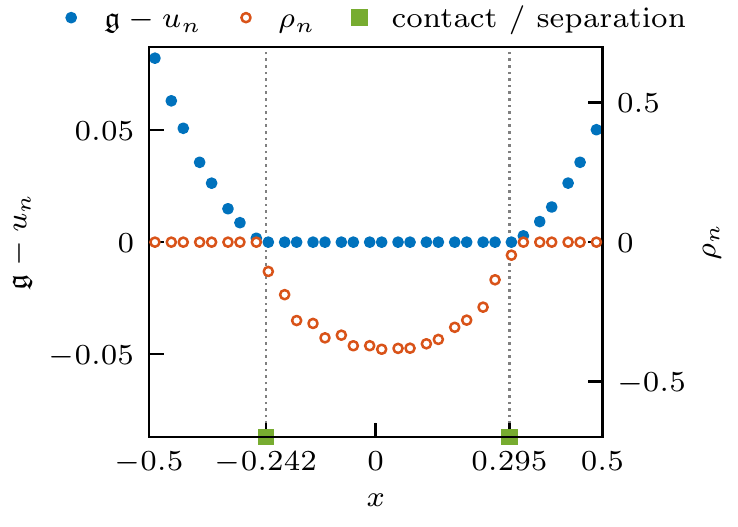}
        \caption{Contact, $\lambda = 1$}
    \end{subfigure}
    \hfill
    \begin{subfigure}[t]{0.48\textwidth}
        \centering
        \includegraphics[width=\textwidth]{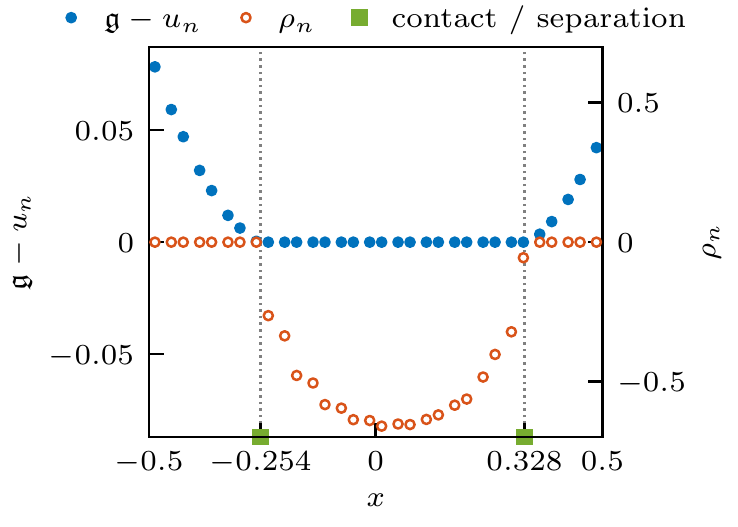}
        \caption{Contact, $\lambda = 10^{4}$}
    \end{subfigure}\\[1ex]
    \begin{subfigure}[t]{0.48\textwidth}
        \centering
        \includegraphics[width=\textwidth]{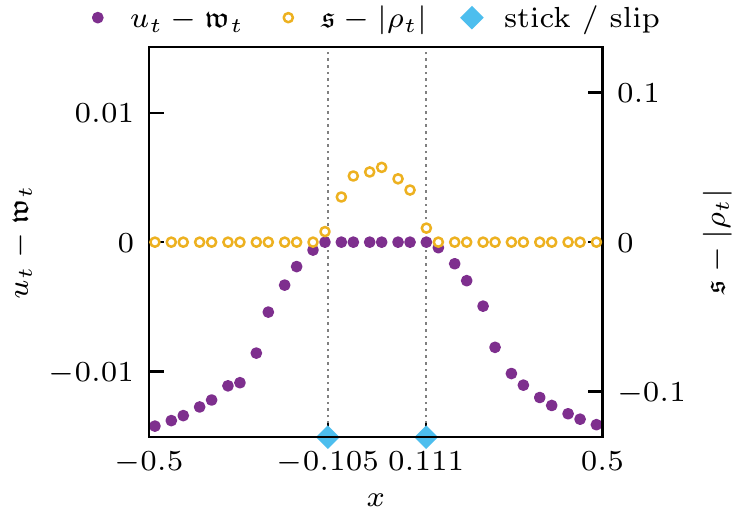}
        \caption{Friction, $\lambda = 1$}
    \end{subfigure}
    \hfill
    \begin{subfigure}[t]{0.48\textwidth}
        \centering
        \includegraphics[width=\textwidth]{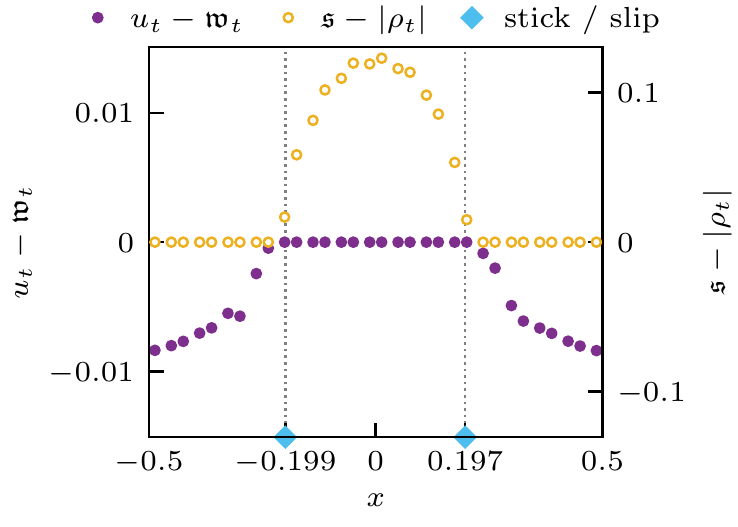}
        \caption{Friction, $\lambda = 10^{4}$}
    \end{subfigure}
    \caption{Discrete contact and friction conditions at the contact nodes for the Hertz-type problem (\cref{sec:num-hc}) in step $2$, computed with treatment (G) and $N = 16$. Dotted lines mark the transitions of the reference solution.}
    \label{fig:hc-law-g}
\end{figure}

\emph{Observations} (\cref{tab:hc-a,tab:hc-g}). For both treatments, the rates are about $1$ to $1.3$ for the stress and the displacement in the discrete $H^{1}$ norm, $1.5$ to $2$ for the displacement in $L^{2}$, and about $1.5$ for the contact traction, lower than in \cref{sec:num-mms} because of the singularities of the solution. The two treatments give similar errors in the stress and the displacement, whereas (G) gives about half the error of (A) in the contact traction. The errors for $\lambda = 10^{4}$ are larger than those for $\lambda = 1$, but the two solutions differ (see below), and the errors for $\lambda = 10^{8}$ agree with those for $\lambda = 10^{4}$; hence the errors do not deteriorate as $\lambda$ grows.

\Cref{fig:hc-law-a,fig:hc-law-g} show $\gfr - u_{n}$, $\rho_{n}$, $u_{t} - \wfr_{t}$, and $\sfr - \abs{\rho_{t}}$ at the contact nodes: the contact-friction law of \cref{prop:disc-law} holds exactly at every node, and the zones of stick, slip, and separation can be read off directly. Compared with $\lambda = 1$, the nearly incompressible body for $\lambda = 10^{4}$ resists the indentation of step $1$ more strongly, so the contact pressure is higher. Since $\sfr^{2} = \Ffr \abs{\rho^{1}_{n}}$, the friction bound of step $2$ is higher as well; hence a larger part of the contact zone sticks, and the slip is smaller. Treatments (A) and (G) show the same differences, so they come from the solutions and not from the discretizations.

\begin{remark}[Choice between (A) and (G)] \label[remark]{rmk:a-vs-g}
    For smooth solutions, (G) is more accurate than (A) and attains higher rates. When the regularity of the solution limits the rates, the two treatments give similar errors in the stress and the displacement. Since (G) samples the contact zone at twice as many nodes, it gives a more accurate contact traction in both cases; the price is that its active-set method needs up to three more iterations, and on the finest mesh the computation takes $10$--$20\%$ longer.
\end{remark}

\section{Conclusions} \label{sec:concl}

We have shown that a strongly symmetric SDG discretization yields a multiplier method for Signorini--Tresca frictional contact without penalty, Nitsche, or stabilization parameters: the contact-friction law holds exactly at every contact node, the scheme is stable uniformly in $\lambda$ and in the friction bound, and, for the edge-mean treatment, the error estimates are optimal and uniform in $\lambda$ for solutions in $H^{r}$, $3/2 < r < 5/2$, without assumptions on the structure of the solution or a constant friction bound. Since the law holds exactly, the zones of stick, slip, and separation can be read off directly from the nodal values, as required for slip detection in tactile sensing.

The present work is restricted to two dimensions, and its extension to three dimensions is not straightforward. In two dimensions, the slip has only two possible directions, whereas in three dimensions it may point in any direction of the tangent plane, and the admissible tangential tractions form a disc. This calls for a finer analysis of the tangential part, possibly under additional assumptions on the slip direction, which we leave to future work.

\appendix

\section{Proof of the Symmetrization Lemma} \label[appendix]{app:sym}

This appendix proves \cref{lem:sym}. Let
\begin{align*}
    W_{h} \defeq \{ \vect{w} \in \Pc_{2} (\Tc_{h}; \Vb) \cap H^{1} (\Omega; \Vb) : \vect{w} = \vect{0} \text{ on } \Gamma_{\lab{N}} \cup \Gamma_{\lab{C}} \}.
\end{align*}

\begin{lemma}[Scott--Vogelius pair with a partial boundary condition] \label[lemma]{lem:sv}
    For every $q_{h} \in \Pc_{1} (\Tc_{h}; \Rb)$ there is $\vect{w}_{h} \in W_{h}$ with $\divg \vect{w}_{h} = q_{h}$ and $\norm{\grad \vect{w}_{h}} \lesssim \norm{q_{h}}$.
\end{lemma}

\begin{proof}
    Let $c \defeq \int_{\Omega} q_{h}$, and let $\vect{\zeta}_{h} \in W_{h}$ satisfy
    \begin{align} \label{prf:sv-1}
        \int_{\Omega} \divg \vect{\zeta}_{h} = 1, \qquad \norm{\grad \vect{\zeta}_{h}} \lesssim 1;
    \end{align}
    such a field is constructed below. By \cref{prf:sv-1}, $q_{h} - c \divg \vect{\zeta}_{h} \in \Pc_{1} (\Tc_{h}; \Rb)$ has zero mean. As $\Tc_{h}$ is an Alfeld split, the Scott--Vogelius pair \cite{guzman2018inf} gives a continuous piecewise $\Pc_{2}$ field $\vect{w}^{0}_{h}$ vanishing on $\partial \Omega$ with $\divg \vect{w}^{0}_{h} = q_{h} - c \divg \vect{\zeta}_{h}$ and $\norm{\grad \vect{w}^{0}_{h}} \lesssim \norm{q_{h} - c \divg \vect{\zeta}_{h}}$. Then $\vect{w}_{h} \defeq \vect{w}^{0}_{h} + c \, \vect{\zeta}_{h} \in W_{h}$ satisfies $\divg \vect{w}_{h} = q_{h}$, and, since $\norm{\divg \vect{\zeta}_{h}} \le \sqrt{2} \norm{\grad \vect{\zeta}_{h}}$, $\abs{c} \le \abs{\Omega}^{1/2} \norm{q_{h}}$, and \cref{prf:sv-1} holds,
    \begin{align*}
        \norm{\grad \vect{w}_{h}} \le \norm{\grad \vect{w}^{0}_{h}} + \abs{c} \norm{\grad \vect{\zeta}_{h}} \lesssim \norm{q_{h}} + \abs{c} \big( \norm{\divg \vect{\zeta}_{h}} + \norm{\grad \vect{\zeta}_{h}} \big) \lesssim \norm{q_{h}}.
    \end{align*}

    It remains to construct $\vect{\zeta}_{h}$. Since $\abs{\Gamma_{\lab{D}}} > 0$, there is $\vect{\zeta} \in H^{1} (\Omega; \Vb)$, independent of $h$, with $\vect{\zeta} = \vect{0}$ on $\Gamma_{\lab{N}} \cup \Gamma_{\lab{C}}$ and $\int_{\Gamma_{\lab{D}}} \vect{\zeta} \cdot \vect{n} = 1$, e.g., a smooth cut-off function supported near an interior point of a straight part of $\Gamma_{\lab{D}}$, multiplied by the outward normal there and normalized. Let $\Pi^{\lab{SZ}}_{h} \vect{\zeta}$ be its Scott--Zhang interpolant \cite{scott1990finite} into the continuous piecewise $\Pc_{2}$ functions on $\Tc_{h}$, with the boundary nodes on $\overline{\Gamma_{\lab{N}} \cup \Gamma_{\lab{C}}}$ assigned to edges in $\Gamma_{\lab{N}} \cup \Gamma_{\lab{C}}$. Then $\Pi^{\lab{SZ}}_{h} \vect{\zeta} = \vect{0}$ on $\Gamma_{\lab{N}} \cup \Gamma_{\lab{C}}$, and, by its local stability and approximation properties,
    \begin{align} \label{prf:sv-2}
        \norm{\grad \Pi^{\lab{SZ}}_{h} \vect{\zeta}} \lesssim \norm{\vect{\zeta}}_{1}, \qquad \sum_{K \in \Tc_{h}} \Big( h_{K}^{-2} \norm{\vect{\zeta} - \Pi^{\lab{SZ}}_{h} \vect{\zeta}}_{K}^{2} + \norm{\grad (\vect{\zeta} - \Pi^{\lab{SZ}}_{h} \vect{\zeta})}_{K}^{2} \Big) \lesssim \norm{\vect{\zeta}}_{1}^{2}.
    \end{align}
    Its flux through $\Gamma_{\lab{D}}$ need not be $1$; we correct it edge by edge. For $e \in \Fc^{\lab{D}}_{h}$, let $K_{e} \in \Tc_{h}$ be the subtriangle with primal edge $e$ and $b_{e}$ the product of the barycentric coordinates of $K_{e}$ associated with the endpoints of $e$, extended by zero; $b_{e}$ is continuous and piecewise $\Pc_{2}$, vanishes on $\partial K_{e} \setminus e$, and $\int_{e} b_{e} = h_{e} / 6$. Set
    \begin{align*}
        \vect{\zeta}_{h} \defeq \Pi^{\lab{SZ}}_{h} \vect{\zeta} + \sum_{e \in \Fc^{\lab{D}}_{h}} \alpha_{e} b_{e} \vect{n}_{e}, \qquad \alpha_{e} \defeq \frac{6}{h_{e}} \int_{e} (\vect{\zeta} - \Pi^{\lab{SZ}}_{h} \vect{\zeta}) \cdot \vect{n}_{e}.
    \end{align*}
    Then $\vect{\zeta}_{h} \in W_{h}$ and $\int_{e} \vect{\zeta}_{h} \cdot \vect{n}_{e} = \int_{e} \vect{\zeta} \cdot \vect{n}_{e}$ for every $e \in \Fc^{\lab{D}}_{h}$; since $\vect{\zeta}_{h} = \vect{0}$ on $\Gamma_{\lab{N}} \cup \Gamma_{\lab{C}}$,
    \begin{align*}
        \int_{\Omega} \divg \vect{\zeta}_{h} = \int_{\Gamma_{\lab{D}}} \vect{\zeta}_{h} \cdot \vect{n} = \int_{\Gamma_{\lab{D}}} \vect{\zeta} \cdot \vect{n} = 1.
    \end{align*}
    By the Cauchy--Schwarz inequality and the trace inequality on $K_{e}$,
    \begin{align*}
        \abs{\alpha_{e}} \le 6 h_{e}^{-1/2} \norm{\vect{\zeta} - \Pi^{\lab{SZ}}_{h} \vect{\zeta}}_{e} \lesssim h_{e}^{-1} \norm{\vect{\zeta} - \Pi^{\lab{SZ}}_{h} \vect{\zeta}}_{K_{e}} + \norm{\grad (\vect{\zeta} - \Pi^{\lab{SZ}}_{h} \vect{\zeta})}_{K_{e}},
    \end{align*}
    and $\norm{\grad b_{e}}_{K_{e}} \lesssim 1$ by scaling. The $K_{e}$ are pairwise distinct, so by \cref{prf:sv-2}, $\norm{\grad \vect{\zeta}_{h}}^{2} \lesssim \norm{\vect{\zeta}}_{1}^{2} + \sum_{e \in \Fc^{\lab{D}}_{h}} \alpha_{e}^{2} \lesssim \norm{\vect{\zeta}}_{1}^{2} \lesssim 1$. This is \cref{prf:sv-1}.
\end{proof}

Then \cref{lem:sym} follows as in \cite{yang2026hybridized}. For $\matr{\tau}_{h} \in \Sigma_{h}$, \cref{lem:sv} gives $\vect{w}_{h} \in W_{h}$ with $\divg \vect{w}_{h} = \tau_{h, 21} - \tau_{h, 12}$ and $\norm{\grad \vect{w}_{h}} \lesssim \norm{\tau_{h, 21} - \tau_{h, 12}}$; let $\mathcal{S}_{h} \matr{\tau}_{h} \defeq \matr{\tau}_{h} + \curl \vect{w}_{h}$, where $\curl \vect{w}$ has the rows $(- \partial_{2} w_{i}, \partial_{1} w_{i})$, $i = 1, 2$. Then $\mathcal{S}_{h} \matr{\tau}_{h}$ is symmetric, since $(\curl \vect{w}_{h})_{12} - (\curl \vect{w}_{h})_{21} = \divg \vect{w}_{h}$, and $\norm{\mathcal{S}_{h} \matr{\tau}_{h} - \matr{\tau}_{h}} = \norm{\grad \vect{w}_{h}} \lesssim \norm{\tau_{h, 21} - \tau_{h, 12}}$. Since $\curl \vect{w}_{h}$ is divergence free with continuous normal components, $\vect{v}_{h} = \vect{0}$ on $\Gamma_{\lab{D}}$, and $\vect{w}_{h} = \vect{0}$ on $\Gamma_{\lab{N}} \cup \Gamma_{\lab{C}}$,
\begin{align*}
    b^{\ast}_{h} (\vect{v}_{h}, \curl \vect{w}_{h}) = - (\vect{v}_{h}, \partial_{t} \vect{w}_{h})_{\partial \Omega} = 0, \qquad \forall \, \vect{v}_{h} \in U_{h, 0},
\end{align*}
so $b^{\ast}_{h} (\vect{v}_{h}, \mathcal{S}_{h} \matr{\tau}_{h}) = b^{\ast}_{h} (\vect{v}_{h}, \matr{\tau}_{h})$.

\section{Proofs of \texorpdfstring{\cref{lem:prod-est,lem:trunc}}{Lemmas 5.5 and 5.6}} \label[appendix]{app:tech}

\subsection{Product of means of a complementary pair} \label[subappendix]{app:prod-est}

\begin{proof}[Proof of \cref{lem:prod-est}]
    By scaling, it suffices to prove \cref{eq:prod-est} for $e = (0, 1)$, where $h_{e} = 1$. Let $m_{a}$ and $m_{b}$ be the measures of $\{ a = 0 \}$ and $\{ b = 0 \}$; since $a b = 0$, $m_{a} + m_{b} \ge 1$. If $m_{a} = 0$, then $b = 0$ a.e., and if $m_{b} = 0$, then $a = 0$ a.e.; in both cases the left-hand side of \cref{eq:prod-est} vanishes. Let $m_{a}, m_{b} > 0$. If $f \in H^{\theta} (0, 1)$ vanishes on a set of measure $m > 0$, integrating $\abs{f (x)}^{2} = \abs{f (x) - f (y)}^{2}$ over $y$ in that set and $x \in (0, 1)$, and using $\abs{x - y} \le 1$, gives
    \begin{align} \label{prf:prod-est-1}
        m \norm{f}_{(0, 1)}^{2} \le \abs{f}_{H^{\theta} (0, 1)}^{2}.
    \end{align}
    Since $a$ is absolutely continuous, $a' = 0$ a.e.\ on $\{ a = 0 \}$: the points of $\{ a = 0 \}$ at which $a$ is not differentiable or which are isolated form a null set, and every other point of $\{ a = 0 \}$ is a limit of zeros of $a$ at which $a$ is differentiable, so that $a'$ vanishes there. Moreover, since $m_{a} > 0$, $a (x_{0}) = 0$ for some $x_{0}$, so $\abs{a (x)} = \abs{\int_{x_{0}}^{x} a'} \le \norm{a'}_{(0, 1)}$ by the Cauchy--Schwarz inequality. With \cref{prf:prod-est-1} for $f = a'$, this gives
    \begin{align} \label{prf:prod-est-2}
        \abs{\overline{a}^{\, e}} \le (1 - m_{a}) \max \abs{a} \le (1 - m_{a}) \norm{a'}_{(0, 1)} \le (1 - m_{a}) \, m_{a}^{-1/2} \abs{a'}_{H^{\theta} (0, 1)},
    \end{align}
    and, by the Cauchy--Schwarz inequality on $\{ b \ne 0 \}$ and \cref{prf:prod-est-1} for $f = b$,
    \begin{align} \label{prf:prod-est-3}
        \abs{\overline{b}^{\, e}} \le (1 - m_{b})^{1/2} \norm{b}_{(0, 1)} \le (1 - m_{b})^{1/2} \, m_{b}^{-1/2} \abs{b}_{H^{\theta} (0, 1)}.
    \end{align}
    Since $1 - m_{a} \le m_{b}$ and $1 - m_{b} \le m_{a}$,
    \begin{align} \label{prf:prod-est-4}
        (1 - m_{a}) \, m_{a}^{-1/2} \, (1 - m_{b})^{1/2} \, m_{b}^{-1/2} \le m_{b} \, m_{a}^{-1/2} \, m_{a}^{1/2} \, m_{b}^{-1/2} = m_{b}^{1/2} \le 1.
    \end{align}
    Multiplying \cref{prf:prod-est-2,prf:prod-est-3} and using \cref{prf:prod-est-4} gives \cref{eq:prod-est}.
\end{proof}

\subsection{Truncation at zeros} \label[subappendix]{app:trunc}

The proof of \cref{lem:trunc} applies the following fractional Hardy inequality on the components of $E$.

\begin{lemma}[Fractional Hardy inequality] \label[lemma]{lem:hardy}
    Let $\theta \in (1/2, 1)$. There is $C_{\theta}$, depending only on $\theta$, such that, for every bounded open interval $I$ with left endpoint $x_{0}$ and every $f \in H^{\theta} (I)$ with $f (x_{0}) = 0$,
    \begin{align*}
        \int_{I} \frac{\abs{f (x)}^{2}}{(x - x_{0})^{2 \theta}} \, \mathrm{d} x \le C_{\theta} \abs{f}_{H^{\theta} (I)}^{2}.
    \end{align*}
    By reflection, the same holds with the right endpoint.
\end{lemma}

\begin{proof}
    \emph{Reduction to the means.} For $k \ge 0$, let $I_{k} \defeq (x_{0} + 2^{- k - 1} \abs{I}, x_{0} + 2^{- k} \abs{I})$, so that $\abs{I_{k}} = 2^{- k - 1} \abs{I}$, and let $m_{k}$ be the mean of $f$ over $I_{k}$. Since $x - x_{0} \ge \abs{I_{k}}$ on $I_{k}$, by $(a + b)^{2} \le 2 a^{2} + 2 b^{2}$ and \cref{eq:mean-approx} on $I_{k}$,
    \begin{align} \label{prf:hardy-1}
        \begin{aligned}
        \int_{I_{k}} \frac{\abs{f (x)}^{2}}{(x - x_{0})^{2 \theta}} \, \mathrm{d} x &\le 2 \abs{I_{k}}^{- 2 \theta} \big( \norm{f - m_{k}}_{I_{k}}^{2} + \abs{I_{k}} \, m_{k}^{2} \big) \\
        &\le 2 \abs{f}_{H^{\theta} (I_{k})}^{2} + 2 \abs{I_{k}}^{1 - 2 \theta} m_{k}^{2}.
        \end{aligned}
    \end{align}

    \emph{Differences of means.} Let $A_{k} \defeq \abs{f}_{H^{\theta} (I_{k} \cup I_{k + 1})}^{2}$. Since $m_{k} - m_{k + 1}$ is the mean of $f (x) - f (y)$ over $I_{k} \times I_{k + 1}$, and $\abs{x - y} \le \abs{I_{k}} + \abs{I_{k + 1}} = 3 \abs{I_{k + 1}}$ there, the Cauchy--Schwarz inequality gives
    \begin{align} \label{prf:hardy-2}
        \begin{aligned}
        \abs{m_{k} - m_{k + 1}}^{2} &\le \frac{1}{\abs{I_{k}} \abs{I_{k + 1}}} \int_{I_{k}} \int_{I_{k + 1}} \abs{f (x) - f (y)}^{2} \, \mathrm{d} y \, \mathrm{d} x \\
        &\le \frac{(3 \abs{I_{k + 1}})^{1 + 2 \theta}}{\abs{I_{k}} \abs{I_{k + 1}}} \, \frac{A_{k}}{2} = c_{\theta}^{2} \abs{I_{k}}^{2 \theta - 1} A_{k},
        \end{aligned}
    \end{align}
    with $c_{\theta}^{2} \defeq 3^{1 + 2 \theta} 2^{- 2 \theta}$.

    \emph{Bound on the means.} Since $f$ is continuous \cite[Thm.~1.4.4.1]{grisvard1985elliptic} and $f (x_{0}) = 0$, $m_{k} \to 0$, so $m_{k} = \sum_{j \ge k} (m_{j} - m_{j + 1})$. Hence, by \cref{prf:hardy-2} and $\abs{I_{j}} / \abs{I_{k}} = 2^{k - j}$,
    \begin{align*}
        \abs{I_{k}}^{1/2 - \theta} \abs{m_{k}} &\le \abs{I_{k}}^{1/2 - \theta} \sum_{j \ge k} \abs{m_{j} - m_{j + 1}} \\
        &\le c_{\theta} \sum_{j \ge k} \Big( \frac{\abs{I_{j}}}{\abs{I_{k}}} \Big)^{\theta - 1/2} A_{j}^{1/2} = c_{\theta} \sum_{j \ge k} q^{j - k} A_{j}^{1/2},
    \end{align*}
    with $q \defeq 2^{1/2 - \theta} < 1$. By the Cauchy--Schwarz inequality and $\sum_{j \ge k} q^{j - k} = {(1 - q)^{-1}}$, this gives $\abs{I_{k}}^{1 - 2 \theta} m_{k}^{2} \le c_{\theta}^{2} (1 - q)^{-1} \sum_{j \ge k} q^{j - k} A_{j}$. Since $\sum_{j} A_{j} \le 2 \abs{f}_{H^{\theta} (I)}^{2}$ by the definition of the $H^{\theta}$ seminorm, summing over $k$ and exchanging the order of summation give
    \begin{align*}
        \sum_{k \ge 0} \abs{I_{k}}^{1 - 2 \theta} m_{k}^{2} \le \frac{c_{\theta}^{2}}{1 - q} \sum_{j \ge 0} A_{j} \sum_{k = 0}^{j} q^{j - k} \le \frac{c_{\theta}^{2}}{(1 - q)^{2}} \sum_{j \ge 0} A_{j} \le \frac{2 c_{\theta}^{2}}{(1 - q)^{2}} \abs{f}_{H^{\theta} (I)}^{2}.
    \end{align*}
    Summing \cref{prf:hardy-1} over $k$, with the superadditivity for the first term, gives the claim with $C_{\theta} = 2 + 4 c_{\theta}^{2} (1 - q)^{-2}$.
\end{proof}

\begin{proof}[Proof of \cref{lem:trunc}]
    \emph{Reduction to a weighted integral.} If $E = I$, then $f \chi_{E} = f$, and there is nothing to prove; let $E \ne I$. Since $f \chi_{E}$ vanishes on $I \setminus E$, splitting $I \times I$ into $E \times E$, $E \times (I \setminus E)$, $(I \setminus E) \times E$, and $(I \setminus E)^{2}$ gives
    \begin{align} \label{prf:trunc-1}
        \begin{aligned}
        \abs{f \chi_{E}}_{H^{\theta} (I)}^{2} &\le \abs{f}_{H^{\theta} (I)}^{2} + 2 \int_{E} \abs{f (x)}^{2} \int_{I \setminus E} \frac{\mathrm{d} y}{\abs{x - y}^{1 + 2 \theta}} \, \mathrm{d} x \\
        &\le \abs{f}_{H^{\theta} (I)}^{2} + \frac{2}{\theta} \int_{E} \frac{\abs{f (x)}^{2}}{\operatorname{dist} (x, I \setminus E)^{2 \theta}} \, \mathrm{d} x,
        \end{aligned}
    \end{align}
    where the second inequality follows from $\int_{\abs{x - y} \ge \delta} \abs{x - y}^{- 1 - 2 \theta} \, \mathrm{d} y = \delta^{- 2 \theta} / \theta$ with ${\delta = \operatorname{dist} (x, I \setminus E)}$.

    \emph{Bound on each component.} Let $J = (x_{0}, x_{1})$ be a component of $E$; $f$ vanishes at the endpoints of $J$ that lie in $I$, as they belong to $\partial E \cap I$. If $x_{0}, x_{1} \in I$, then $\operatorname{dist} (x, I \setminus E) = x - x_{0}$ on $(x_{0}, x_{1/2})$ and $\operatorname{dist} (x, I \setminus E) = x_{1} - x$ on $(x_{1/2}, x_{1})$, with $x_{1/2}$ the midpoint of $J$; \cref{lem:hardy} on $(x_{0}, x_{1/2})$ and, with the right endpoint, on $(x_{1/2}, x_{1})$, and the superadditivity give
    \begin{align} \label{prf:trunc-2}
        \int_{J} \frac{\abs{f (x)}^{2}}{\operatorname{dist} (x, I \setminus E)^{2 \theta}} \, \mathrm{d} x \le C_{\theta} \abs{f}_{H^{\theta} (J)}^{2}.
    \end{align}
    If only $x_{0} \in I$, then $\operatorname{dist} (x, I \setminus E) = x - x_{0}$ on $J$, and \cref{lem:hardy} on $J$ gives \cref{prf:trunc-2} as well; the case where only $x_{1} \in I$ is symmetric. Summing \cref{prf:trunc-2} over the components of $E$, which are at most countably many, and using the superadditivity, which extends to countable disjoint families by monotone convergence, we bound the last integral in \cref{prf:trunc-1} by $C_{\theta} \abs{f}_{H^{\theta} (I)}^{2}$; hence $\abs{f \chi_{E}}_{H^{\theta} (I)}^{2} \le (1 + 2 C_{\theta} / \theta) \abs{f}_{H^{\theta} (I)}^{2}$, which is \cref{lem:trunc} with $C = (1 + 2 C_{\theta} / \theta)^{1/2}$.
\end{proof}

\section{Hybridization and Solver} \label[appendix]{app:hyb}

The scheme \sysref{eq:sch-mult-1}{L$_{h}$} is solved by a primal-dual active-set method; each step is a linear problem, which is hybridized as in \cite{yang2026hybridized} and reduced by local static condensation to a system on the mesh skeleton. For nearly incompressible materials, the hybridized scheme is modified so that the local problems are stable uniformly in $\lambda$.

\subsection{Hybridized scheme} \label[subappendix]{app:hyb-sch}

The normal continuity of the stress across dual edges is relaxed and reimposed weakly by a multiplier on the dual edges. Let
\begin{align*}
    \widetilde{\Sigma}^{\lab{s}}_{h} \defeq \Pc_{1} (\Tc_{h}; \Sb), \qquad \widehat{U}_{h} \defeq \Pc_{1} (\Fc^{\lab{dl}}_{h}; \Vb),
\end{align*}
be the spaces of fully discontinuous symmetric stresses and of displacement traces on the dual edges, and extend $b_{h}$ to $\widetilde{\Sigma}^{\lab{s}}_{h}$ by
\begin{align*}
    b_{h} (\matr{\tau}_{h}, \vect{v}_{h}) \defeq (\matr{\tau}_{h}, \grad \vect{v}_{h})_{\Tc_{h}} - \sum_{e \in \Fc^{\lab{dl}}_{h}} \int_{e} \jump{(\matr{\tau}_{h} \cdot \vect{n}) \cdot \vect{v}_{h}},
\end{align*}
which agrees with \cref{eq:bh} on $\Sigma_{h}$; $b^{\ast}_{h}$ is defined by \cref{eq:bh-star} also on $\widetilde{\Sigma}^{\lab{s}}_{h}$. The hybridized scheme reads: find $(\matr{\sigma}_{h}, \vect{u}_{h}, \hat{\vect{u}}_{h}, \vect{\rho}_{h}) \in \widetilde{\Sigma}^{\lab{s}}_{h} \times U_{h, 0} \times \widehat{U}_{h} \times \Lambda^{\lab{ad}, \star}_{h}$ such that
\begin{empheq}[left=\empheqlbrace]{alignat=2}
    &(\Ac \matr{\sigma}_{h}, \matr{\tau}_{h}) - b^{\ast}_{h} (\vect{u}_{h}, \matr{\tau}_{h}) - (\hat{\vect{u}}_{h}, \jump{\matr{\tau}_{h} \cdot \vect{n}})_{\Fc^{\lab{dl}}_{h}} = 0, &\quad &\forall \, \matr{\tau}_{h} \in \widetilde{\Sigma}^{\lab{s}}_{h}, \tag{H$_{h}$.1} \label{eq:hyb-1} \\
    &b_{h} (\matr{\sigma}_{h}, \vect{v}_{h}) - \langle \vect{\rho}_{h}, \vect{v}_{h} \rangle_{\star} = \ell (\vect{v}_{h}), &\quad &\forall \, \vect{v}_{h} \in U_{h, 0}, \tag{H$_{h}$.2} \label{eq:hyb-2} \\
    &(\jump{\matr{\sigma}_{h} \cdot \vect{n}}, \hat{\vect{v}}_{h})_{\Fc^{\lab{dl}}_{h}} = 0, &\quad &\forall \, \hat{\vect{v}}_{h} \in \widehat{U}_{h}, \tag{H$_{h}$.3} \label{eq:hyb-3} \\
    &\langle \vect{\eta}_{h} - \vect{\rho}_{h}, \vect{u}_{h} - \dfr \rangle_{\star} \ge 0, &\quad &\forall \, \vect{\eta}_{h} \in \Lambda^{\lab{ad}, \star}_{h}. \tag{H$_{h}$.4} \label{eq:hyb-4}
\end{empheq}
\Cref{eq:hyb-3} gives $\matr{\sigma}_{h} \in \Sigma^{\lab{s}}_{h}$, and for $\matr{\tau}_{h} \in \Sigma^{\lab{s}}_{h}$ the multiplier term in \cref{eq:hyb-1} vanishes; hence $(\matr{\sigma}_{h}, \vect{u}_{h}, \vect{\rho}_{h})$ solves \sysref{eq:sch-mult-1}{L$_{h}$}.

\subsection{Primal-dual active-set method} \label[subappendix]{app:hyb-pdas}

By \cref{prop:disc-law}, \cref{eq:hyb-4} together with $\vect{\rho}_{h} \in \Lambda^{\lab{ad}, \star}_{h}$ is equivalent to the nodal conditions \cref{eq:disc-norm,eq:disc-tang}, and these are equivalent, for any $c > 0$, to
\begin{align} \label{eq:ncp}
    \begin{aligned}
    \rho_{h, n}^{\kappa} &= \min \big( 0, \rho_{h, n}^{\kappa} - c \, (u_{h, n}^{\kappa} - \gfr^{\kappa}) \big), \\
    \rho_{h, t}^{\kappa} &= \max \Big( - \sfr^{\kappa}, \min \big( \sfr^{\kappa}, \rho_{h, t}^{\kappa} - c \, (u_{h, t}^{\kappa} - \wfr_{t}^{\kappa}) \big) \Big),
    \end{aligned}
    & &\forall \, \kappa \in \Kc^{\star}_{h}.
\end{align}
The primal-dual active-set method, a semismooth Newton method for \cref{eq:ncp} \cite{hueber2008primaldual, wohlmuth2011variationally}, iterates as follows. Given an iterate $(\vect{u}_{h}, \vect{\rho}_{h})$, let $y^{\kappa} \defeq \rho_{h, n}^{\kappa} - c \, (u_{h, n}^{\kappa} - \gfr^{\kappa})$ and $z^{\kappa} \defeq \rho_{h, t}^{\kappa} - c \, (u_{h, t}^{\kappa} - \wfr_{t}^{\kappa})$.
\begin{enumerate}
    \item Active set: node $\kappa$ is in contact if $y^{\kappa} < 0$ and separated otherwise; it sticks if $\lvert z^{\kappa} \rvert < \sfr^{\kappa}$ and slips otherwise.
    \item Linear problem: solve \cref{eq:hyb-1,eq:hyb-2,eq:hyb-3} with, at each node, $u_{h, n}^{\kappa} = \gfr^{\kappa}$ (contact) or $\rho_{h, n}^{\kappa} = 0$ (separation), and $u_{h, t}^{\kappa} = \wfr_{t}^{\kappa}$ (stick) or $\rho_{h, t}^{\kappa} = \sfr^{\kappa} \operatorname{sign} z^{\kappa}$ (slip).
    \item Stop when the active set and the slip directions no longer change; the last iterate then satisfies \cref{eq:ncp}, i.e., \cref{eq:hyb-4} holds exactly.
\end{enumerate}

\subsection{Local static condensation} \label[subappendix]{app:hyb-cond}

The spaces $U_{h}$ and $\widetilde{\Sigma}^{\lab{s}}_{h}$ carry no continuity constraint across the dual edges, and there is no coupling term on the dual edges between $\vect{u}_{h}$ and $\matr{\sigma}_{h}$ in the hybridized scheme. These two fields can therefore be eliminated by solving independent problems on each dual element. For $D \in \Tc^{\lab{dl}}_{h}$, let $e_{D}$ be the primal edge in it, $\Tc_{D}$ its subtriangles, $\vect{n}_{D}$ its outward unit normal, $\partial^{\lab{dl}} D$ the set of dual edges on $\partial D$, and let $\widetilde{\Sigma}^{\lab{s}}_{h} (D)$ and $U_{h, 0} (D)$ be the restrictions of the spaces to $D$. Splitting $b^{\ast}_{h}$ and the extended $b_{h}$ over the dual elements gives
\begin{align*}
    b^{\ast}_{D} (\vect{v}_{h}, \matr{\tau}_{h}) &\defeq - (\vect{v}_{h}, \divg \matr{\tau}_{h})_{\Tc_{D}} + (\vect{v}_{h}, \jump{\matr{\tau}_{h} \cdot \vect{n}})_{e_{D}}, \\
    b_{D} (\matr{\tau}_{h}, \vect{v}_{h}) &\defeq (\matr{\tau}_{h}, \grad \vect{v}_{h})_{\Tc_{D}} - (\matr{\tau}_{h} \cdot \vect{n}_{D}, \vect{v}_{h})_{\partial^{\lab{dl}} D}.
\end{align*}

\emph{Local problem.} Given $\hat{\vect{u}}_{h} \in \widehat{U}_{h}$, on each $D \in \Tc^{\lab{dl}}_{h}$ find $(\matr{\sigma}_{h}, \vect{u}_{h}) \in \widetilde{\Sigma}^{\lab{s}}_{h} (D) \times U^{\dfr}_{h} (D)$ such that
\begin{align}
    (\Ac \matr{\sigma}_{h}, \matr{\tau}_{h})_{D} - b^{\ast}_{D} (\vect{u}_{h}, \matr{\tau}_{h}) &= (\hat{\vect{u}}_{h}, \matr{\tau}_{h} \cdot \vect{n}_{D})_{\partial^{\lab{dl}} D}, & &\forall \, \matr{\tau}_{h} \in \widetilde{\Sigma}^{\lab{s}}_{h} (D), \label{eq:loc-1} \\
    b_{D} (\matr{\sigma}_{h}, \vect{v}_{h}) &= (\vect{f}, \vect{v}_{h})_{D} + (\vect{g}_{\lab{N}}, \vect{v}_{h})_{e_{D} \cap \Gamma_{\lab{N}}} + \langle \vect{\rho}_{h}, \vect{v}_{h} \rangle_{\star, e_{D}}, & &\forall \, \vect{v}_{h} \in U^{0}_{h} (D), \label{eq:loc-2}
\end{align}
where $\langle \cdot, \cdot \rangle_{\star, e_{D}}$ is the restriction of $\langle \cdot, \cdot \rangle_{\star}$ to $e_{D}$. If $e_{D}$ is not a contact edge, the contact term is absent and $U^{\dfr}_{h} (D) \defeq U_{h, 0} (D)$. If $e_{D}$ is a contact edge, the conditions of step 2 of \cref{app:hyb-pdas} on $e_{D}$ act as boundary conditions: those on $\vect{u}_{h}$ are essential and define $U^{\dfr}_{h} (D)$, and those on $\vect{\rho}_{h}$ are natural and enter through the contact term. In both cases, $U^{0}_{h} (D)$ denotes the homogeneous counterpart of $U^{\dfr}_{h} (D)$.

\emph{Global problem.} With $\matr{\sigma}_{h} (\hat{\vect{u}}_{h})$ the stress collected from the local solutions, find $\hat{\vect{u}}_{h} \in \widehat{U}_{h}$ such that
\begin{align} \label{eq:glob}
    \sum_{D \in \Tc^{\lab{dl}}_{h}} \big( \matr{\sigma}_{h} (\hat{\vect{u}}_{h}) \cdot \vect{n}_{D}, \hat{\vect{v}}_{h} \big)_{\partial^{\lab{dl}} D} = 0, \qquad \forall \, \hat{\vect{v}}_{h} \in \widehat{U}_{h}.
\end{align}

\subsection{Nearly incompressible materials} \label[subappendix]{app:hyb-incomp}

The local problems \cref{eq:loc-1,eq:loc-2} are not stable uniformly in $\lambda$. Let $D$ be an interior dual element, i.e., one whose boundary consists of dual edges. For a constant $q$, the pair $(\matr{\sigma}_{h}, \vect{u}_{h}) = (q \matr{I}, \vect{0})$ satisfies \cref{eq:loc-2} with zero data, since integration by parts gives $b_{D} (q \matr{I}, \vect{v}_{h}) = q \, (\jump{\vect{v}_{h}} \cdot \vect{n}, 1)_{e_{D}} = 0$ by the continuity of $\vect{v}_{h}$ across $e_{D}$, and it satisfies \cref{eq:loc-1} with zero data up to $(\Ac q \matr{I}, \matr{\tau}_{h})_{D} = q \, (\tr \matr{\tau}_{h}, 1)_{D} / (2 (\lambda + \mu))$, by \cref{eq:compl}. Hence, as $\lambda \to \infty$, the local problem determines $\tr \matr{\sigma}_{h}$ on $D$ only up to an additive constant, and its matrix becomes singular.

The remedy is to take the mean of $\tr \matr{\sigma}_{h}$ on each dual element as a global unknown \cite{yang2026hybridized}. Let
\begin{align*}
    \widetilde{\Sigma}^{\lab{s}}_{h, 0} \defeq \Big\{ \matr{\tau}_{h} \in \widetilde{\Sigma}^{\lab{s}}_{h} : \int_{D} \tr \matr{\tau}_{h} = 0, \ \forall \, D \in \Tc^{\lab{dl}}_{h} \Big\}, \qquad \overline{\Sigma}_{h} \defeq \Pc_{0} (\Tc^{\lab{dl}}_{h}; \Rb),
\end{align*}
so that $\widetilde{\Sigma}^{\lab{s}}_{h} = \widetilde{\Sigma}^{\lab{s}}_{h, 0} \oplus \overline{\Sigma}_{h} \matr{I}$; we write $\matr{\sigma}_{h} = \matr{\sigma}^{0}_{h} + \overline{\sigma}_{h} \matr{I}$ and $\matr{\tau}_{h} = \matr{\tau}^{0}_{h} + \overline{\tau}_{h} \matr{I}$.
Inserting the splitting into \sysref{eq:hyb-1}{H$_{h}$} and testing \cref{eq:hyb-1} separately with $\matr{\tau}^{0}_{h}$ and $\overline{\tau}_{h} \matr{I}$ gives the modified scheme: find $(\matr{\sigma}^{0}_{h}, \overline{\sigma}_{h}, \vect{u}_{h}, \hat{\vect{u}}_{h}, \vect{\rho}_{h}) \in \widetilde{\Sigma}^{\lab{s}}_{h, 0} \times \overline{\Sigma}_{h} \times U_{h, 0} \times \widehat{U}_{h} \times \Lambda^{\lab{ad}, \star}_{h}$ such that
\begin{empheq}[left=\empheqlbrace]{alignat=2}
    &(\Ac \matr{\sigma}^{0}_{h}, \matr{\tau}^{0}_{h}) - b^{\ast}_{h} (\vect{u}_{h}, \matr{\tau}^{0}_{h}) - (\hat{\vect{u}}_{h}, \jump{\matr{\tau}^{0}_{h} \cdot \vect{n}})_{\Fc^{\lab{dl}}_{h}} = 0, &\quad &\forall \, \matr{\tau}^{0}_{h} \in \widetilde{\Sigma}^{\lab{s}}_{h, 0}, \tag{$\overline{\text{H}}_{h}$.1} \label{eq:hybm-1} \\
    &\frac{1}{\lambda + \mu} (\overline{\sigma}_{h}, \overline{\tau}_{h}) - (\vect{u}_{h} \cdot \vect{n}, \overline{\tau}_{h})_{\Fc^{\lab{N}}_{h} \cup \Fc^{\lab{C}}_{h}} - (\hat{\vect{u}}_{h} \cdot \vect{n}, \jump{\overline{\tau}_{h}})_{\Fc^{\lab{dl}}_{h}} = 0, &\quad &\forall \, \overline{\tau}_{h} \in \overline{\Sigma}_{h}, \tag{$\overline{\text{H}}_{h}$.2} \label{eq:hybm-2} \\
    &b_{h} (\matr{\sigma}^{0}_{h}, \vect{v}_{h}) + (\overline{\sigma}_{h}, \vect{v}_{h} \cdot \vect{n})_{\Fc^{\lab{N}}_{h} \cup \Fc^{\lab{C}}_{h}} - \langle \vect{\rho}_{h}, \vect{v}_{h} \rangle_{\star} = \ell (\vect{v}_{h}), &\quad &\forall \, \vect{v}_{h} \in U_{h, 0}, \tag{$\overline{\text{H}}_{h}$.3} \label{eq:hybm-3} \\
    &(\jump{\matr{\sigma}^{0}_{h} \cdot \vect{n}}, \hat{\vect{v}}_{h})_{\Fc^{\lab{dl}}_{h}} + (\jump{\overline{\sigma}_{h}}, \hat{\vect{v}}_{h} \cdot \vect{n})_{\Fc^{\lab{dl}}_{h}} = 0, &\quad &\forall \, \hat{\vect{v}}_{h} \in \widehat{U}_{h}, \tag{$\overline{\text{H}}_{h}$.4} \label{eq:hybm-4} \\
    &\langle \vect{\eta}_{h} - \vect{\rho}_{h}, \vect{u}_{h} - \dfr \rangle_{\star} \ge 0, &\quad &\forall \, \vect{\eta}_{h} \in \Lambda^{\lab{ad}, \star}_{h}. \tag{$\overline{\text{H}}_{h}$.5} \label{eq:hybm-5}
\end{empheq}
where we have used
\begin{gather*}
    (\Ac \matr{\tau}^{0}_{h}, \overline{\tau}_{h} \matr{I}) = 0, \qquad (\Ac \overline{\sigma}_{h} \matr{I}, \overline{\tau}_{h} \matr{I}) = \frac{1}{\lambda + \mu} (\overline{\sigma}_{h}, \overline{\tau}_{h}), \\
    b^{\ast}_{h} (\vect{v}_{h}, \overline{\tau}_{h} \matr{I}) = b_{h} (\overline{\tau}_{h} \matr{I}, \vect{v}_{h}) = (\overline{\tau}_{h}, \vect{v}_{h} \cdot \vect{n})_{\Fc^{\lab{N}}_{h} \cup \Fc^{\lab{C}}_{h}}.
\end{gather*}
The active-set method and the static condensation of \cref{app:hyb-pdas,app:hyb-cond} apply to $(\overline{\text{H}}_{h})$. The local problem on each dual element consists of \cref{eq:hybm-1,eq:hybm-3} restricted to it, with unknowns $\matr{\sigma}^{0}_{h}$ and $\vect{u}_{h}$; the global problem consists of \cref{eq:hybm-2,eq:hybm-4}, with unknowns $\hat{\vect{u}}_{h}$ and $\overline{\sigma}_{h}$. The experiments in \cref{sec:num} use the modified scheme.

\bibliographystyle{plain}
\bibliography{reference}

\end{document}